\documentclass[preprint]{elsarticle}
\usepackage[hidelinks]{hyperref}
\usepackage{pgfplots}
\usepackage{fullpage}
\pgfplotsset{compat=newest}
\usepgfplotslibrary{groupplots}
\usepackage{graphicx}
\usepackage{acro}
\usepackage{natbib}
\usepackage{amsmath}
\usepackage{amssymb}
\usepackage{subcaption}
\usepackage{algorithm}
\usepackage{algpseudocode}  % instead of algorithmic
\usepackage{url}
\usepackage{booktabs}
\usepackage{eso-pic} % For the background picture on the title page
\makeatletter
\def\sf@counterlist{}
\makeatother
\usepackage{caption} % Coloured captions
\usepackage{transparent}
\usepackage{tikz}
\usetikzlibrary{arrows.meta,positioning,fit,backgrounds,calc}
\usepackage{pgfplots}
\usepackage{multirow}
\usepackage{subcaption}
\usepackage{svg}

\newcommand{\lifex}[1]{\texttt{life\textsuperscript{#1}}}
\newcommand{\dealII}[1]{\texttt{deal{#1}}}
\newif\ifreview
\reviewtrue
\usepackage[normalem]{ulem}
\usepackage{cancel}

\DeclareAcronym{PDE}{
    short = PDE,
    long = Partial Differential Equation,
    short-plural = s,
    long-plural = s
}
\DeclareAcronym{FEM}{
    short = FEM,
    long = Finite Element Method
}
\DeclareAcronym{FE}{
    short = FE,
    long = Finite Element,
    long-plural = Finite Elements,
    short-plural = FEs
}
\DeclareAcronym{IN}{
    short=\textsc{Internodes},
    long=INTERpolation for NOnconforming DEcompositionS
}

\journal{Computers \& Mathematics with Applications}

\date{December 2026}

\begin{document}

\begin{frontmatter}

    \title{A Parallel Implementation of the INTERNODES Method for Non-Conforming Interface Coupling: Accuracy and Scalability Analysis}
    \author[label1]{Filippo Zacchei\corref{cor1}}
    \ead{filippo.zacchei@polimi.it}
    \author[label1]{Agnese Dall'Olio}
    \author[label1,label2]{Michele Bucelli}
    \author[label3]{Pasquale Claudio Africa}
    \author[label4]{Paola Gervasio}
    \cortext[cor1]{Corresponding author: Filippo Zacchei}
    \address[label1]{Politecnico di Milano, MOX - Dept.\ of Mathematics, p.za Leonardo da Vinci, 32, Milano, 20133, Italy,}
    \address[label2]{Oden Institute for Computational Engineering and Sciences, University of Texas at Austin, 201 E 24th St, 78712 Austin, Texas, USA}
    \address[label3]{mathLab, Mathematics Area, SISSA Scuola Internazionale Superiore di Studi Avanzati, Via Bonomea 265, Trieste, 34136, Italy,}
    \address[label4]{Universit\`a di Brescia, DICATAM, via Branze 43, Brescia, 25123, Italy.}
    \begin{abstract}
    We present an efficient parallel implementation of the \textsc{Internodes} 
    method for the numerical solution of PDEs on computational domains split into 
    two subdomains with non-conforming interfaces. The coupling between the two 
    subdomains is enforced through local interpolation operators that transfer 
    solution traces and flux information across non-matching meshes, yielding a 
    block system solved via a preconditioned Schur complement approach. 
    The performance of this implementation is assessed on 3D reaction-diffusion 
    problems in different geometrical configurations, including hybrid discretizations.
    The implementation is built upon the \dealII{.II} library and embeds \lifex{x} components,
    and supports both non-conforming discretization and geometry.
    Numerical results confirm the expected convergence properties of the method 
    and show the robustness of the preconditioned Schur complement solver. 
    Strong-scaling experiments demonstrate good parallel efficiency up to 768 MPI processes on problems with up to 19 million degrees
    of freedom.
    \end{abstract}

\end{frontmatter}

%%%%%%%%%%%%%%%%%%%%%%%%%%%%%%%%%%%%%%%%%%%%%%%%%%%%%%%%%%%%%%%%%%%%%%%%%%%%%%%%%
\section{Introduction}
In recent years, the development of numerical schemes for \acp{PDE} \cite{glowinski2008partial}, supported by increasingly powerful computational infrastructures \cite{dongarra2011international}, has greatly enhanced the capability of modeling and predicting the behaviour of complex physical systems \cite{Bucelli2023,Antonietti2024}.
However, scientific simulations often entail significant computational burdens, particularly when dealing with multi-physics \cite{FEDELE2023115983,keyes2013multiphysics} or multi-component problems \cite{bothe2011maxwell}. This is especially evident in scenarios where interactions between different subsystems must be accurately captured, such as in contact mechanics \cite{Voet2022,Puso2004,DeLorenzis2017} or fluid-structure interactions \cite{Lozovskiy2019,Deparis2006,Souli2000,Bucelli22}.
In such contexts, the intrinsic complexity of each problem is substantially amplified by the need to manage the interdependencies at the interface. 

A particularly demanding configuration arises when the numerical solution of partial differential equations is carried out on computational domains subdivided into subdomains featuring \textit{non-conforming} interfaces \cite{QuarteroniValli1999,toselli-widlund,Lombardi2012,Reymond2013,Parolini2005}.
We distinguish between \emph{discretization non-conformity} and \emph{geometric non-conformity} \cite{Deparis2016,Gervasio2020-IGA}. In the first case, the two interfaces coincide at the geometrical level, and the non-conformity is induced by independent discretizations inside the corresponding subdomains (e.g., Finite Element Methods (FEM) \cite{belgacem1999mortar,becker2003finite} or Spectral Element Methods (SEM) \cite{maday1988nonconforming} with different mesh sizes and polynomial degrees).
In the second case, the interfaces are two different geometric objects featuring gaps and holes. This occurs, e.g., when polygonal lines approximate curved edges.

To address this issue, the \ac{IN} method was introduced in \cite{Deparis2016} to compute FEM and/or SEM solutions of second-order elliptic boundary value problems.
Later, \ac{IN} was extended to Fluid-Structure-Interaction (FSI) problems \cite{Deparis2016-FSI}, Stokes-Darcy coupling to simulate the filtration of fluids in porous media \cite{Gervasio2018-heteroDD24}, and contact problems \cite{Voet2022}. In \cite{Forti2017}, \ac{IN} was employed within a parallel monolithic solver for large-scale fluid-structure interaction problems, where the non-conforming discretization was found to increase the computational time by about 15\% with respect to the conforming one; the cost of the interpolation operators was not reported separately. In \cite{Gervasio2020-IGA}, the \ac{IN} method was applied to deal with non-conforming multi-patch geometries in Isogeometric Analysis.

For second-order elliptic problems, the \ac{IN} method enforces coupling across non-conforming interfaces through two interpolation operators, used to transfer the solution trace and the associated flux information between subdomains. Under suitable assumptions, the method is well-posed and achieves optimal convergence rates \cite{Gervasio2018}. The resulting formulation leads to a block system that can be efficiently solved through a Schur complement approach  \cite{zhang2006schur,toselli-widlund,QuarteroniValli1999} and supports the construction of an optimal preconditioner \cite{QuarteroniValli1999}.

Compared to established approaches for non-conforming mesh coupling, such as MORTAR methods \cite{Abdoulaev1999,Feng2006,Wohlmuth2001,wohlmuth2012discretization}, the \ac{IN} method offers a different strategy for the treatment of interface conditions. MORTAR methods typically lead to saddle-point formulations with Lagrange multipliers, which may increase both algorithmic and implementation complexity, especially in parallel settings. As discussed in \cite{Mayr2023}, the performance and scalability of MORTAR implementations are highly sensitive to the efficiency of ghosting strategies and load balancing techniques. In this respect, the \ac{IN} formulation, based on local interpolation operators and residual transfer, provides an alternative approach that may be advantageous when a simple and communication-light implementation is sought.

The novelty of this paper consists in introducing an efficient parallel implementation of the \ac{IN} method based on the \dealII{.II} \cite{bangerth2007deal,africa2024dealii96} library, from which it inherits core structures and algebraic methods, with some components derived from \lifex{x} \cite{africa2022lifex,bucelli2024lifex}. When the number of interface degrees of freedom is small compared with the overall problem size, the computational cost is mainly driven by the subdomain solves, while interface coupling only requires interpolation-based data transfer. This makes the method attractive for large-scale parallel applications.
When the two interfaces coincide at the geometrical level, we employ Lagrange interpolation. In contrast, for geometrically non-conforming interfaces, rescaled localized-radial basis function (RL-RBF) interpolation \cite{wendland2005scattered,fasshauer2007meshfree,deparis2014rescaled,salvador2020intergrid,bucelli2024robust,BUCELLI2023116292} is used to ensure accurate data transfer across the two non-matching meshes.
We remark that the interpolation operators devised to handle the coupling are independent of the underlying differential problem, and can therefore be readily applied to vector-valued and time-dependent problems, as well as to nonlinear problems after linearization.

To validate the proposed approach, we present numerical results for reaction-diffusion problems in two distinct geometrical configurations. The first scenario involves two adjacent cubes with geometrically coincident interfaces, where both Lagrange and RL-RBF interpolation are assessed. The second scenario considers a hyper-shell domain with geometrically non-conforming spherical interfaces, for which RL-RBF interpolation is required. 
Our experiments demonstrate strong scalability up to 768 MPI processes, handling up to 19 million DoFs; large RL-RBF support radii, needed for high-order discretizations, remain affordable thanks to a one-time factorization of the RBF matrices.

The remainder of the paper is organized as follows. Section 2 provides a brief overview of the formulation of the \ac{IN} method. Section 3 presents a detailed description of the solution algorithm, with particular emphasis on the preconditioned Schur complement approach and the operations required for the setup and application of the interpolation operators, highlighting aspects relevant to parallel implementation. Section 4 reports numerical results, starting with a verification of accuracy followed by strong scalability studies. Finally, Section 5 offers concluding remarks and discusses possible extensions of the proposed methodology.
%%%%%%%%%%%%%%%%%%%%%%%%%%%%%%%%%%%%%%%%%%%%%%%%%%%%%%%%%%%%%%%%%%%%%%%%%%%%%%%%%

%%%%%%%%%%%%%%%%%%%%%%%%%%%%%%%%%%%%%%%%%%%%%%%%%%%%%%%%%%%%%%%%%%%%%%%%%%%%%%%%%
\section{Methodology: INTERNODES algorithm for elliptic problems}
In this section, we present the mathematical formulation underlying the \ac{IN} methodology. We consider second-order elliptic problems defined on domains decomposed into non-overlapping subdomains with possibly non-conforming interfaces. 

\subsection{Weak formulation in a domain decomposition
framework}

Let us consider a general second-order elliptic boundary value problem defined on a domain $\Omega \subset \mathbb{R}^d$, with $d = 2, 3$, characterized by a Lipschitz boundary $\partial \Omega$, which is decomposed into two disjoint parts: $\partial \Omega_D$ and $\partial \Omega_N$, where Dirichlet and Neumann boundary conditions are prescribed, respectively. Given the data $f$ in $\Omega$ and $g_N$ on $\partial \Omega_N$, the goal is to determine the solution $u$ of the boundary value problem:

\begin{equation}
\left\{
\begin{aligned}
Lu &= f && \text{in } \Omega, \\
u &= 0 && \text{on } \partial \Omega_D, \\
\partial_L u &= g_N && \text{on } \partial \Omega_N,
\end{aligned}
\right.
\label{eq:monolithic}
\end{equation}
where $\partial_L u$ denotes the co-normal derivative associated with the linear differential operator $L$ on the boundary $\partial \Omega$. 

Let $V = H^1_{\partial \Omega_D}(\Omega)$ denote the space of test functions vanishing on $\partial \Omega_D$.
The corresponding variational formulation seeks a function $u \in V$ such that:

\begin{equation}
a(u, v) = F(v) \quad \forall v \in V,
\end{equation}

where $a: V \times V \rightarrow \mathbb{R}$ is the bilinear form induced by the operator $L$, and $F: V \rightarrow \mathbb{R}$ is the linear functional defined as:

\begin{equation}
F(v) = (f, v)_{L^2(\Omega)} + \langle g_N, v \rangle_{L^2(\partial \Omega_N)}.
\end{equation}

We partition $\Omega$ into two non-overlapping subdomains $\Omega_1$ and $\Omega_2$. Let $\Gamma = \partial\Omega_1 \cap \partial\Omega_2$ be the common interface, and for $k = 1, 2$, define $\partial\Omega_{D,k} = \partial\Omega_D \cap \partial\Omega_k$ and $\partial\Omega_{N,k} = \partial\Omega_N \cap \partial\Omega_k$. For simplicity, we assume here that $\overline{\partial \Omega_D} \cap \overline\Gamma = \emptyset$. The formulation accounting for the case $\overline{\partial \Omega_D} \cap \overline\Gamma \neq \emptyset$ is indeed slightly more complex and can be found in \cite[Sect 6.1]{Gervasio2018}.

It can be shown that the original problem \eqref{eq:monolithic} is equivalent to the following transmission problem \cite{quarteroni2014numerical}:

\begin{equation}
\left\{
\begin{aligned}
L_k u_k &= f && \text{in } \Omega_k, \quad k = 1, 2, \\
u_1 &= u_2 && \text{on } \Gamma, \\
\partial_{L_1} u_1 + \partial_{L_2} u_2 &= 0 && \text{on } \Gamma, \\
u_k &= 0 && \text{on } \partial \Omega_{D,k}, \\
\partial_{L_k} u_k &= g_N && \text{on } \partial \Omega_{N,k},
\end{aligned}
\right.
\label{eq:coupled}
\end{equation}
where the subscript $k$ for $k = 1, 2$ denotes the restrictions of the differential operator $L$ and the solution $u$ to $\Omega_k$.
To derive the corresponding weak formulation, we define:

\begin{align}
V_k &= \{v \in H^1(\Omega_k) : v = 0 \text{ on } \partial \Omega_{D,k} \},   \\
V_k^0 &= \{v \in V_k : v = 0 \text{ on } \Gamma \},  \label{eq:eq1b} \\
\Lambda &= \{\lambda \in H^{1/2}(\Gamma) : \exists\, v \in H^1(\Omega) \text{ such that } v|_\Gamma = \lambda \},  \label{eq:eq1c}
\end{align}
where $V_k$ and $V_k^0$ are the test spaces and $\Lambda$ is the trace space on $\Gamma$. We then define the lifting operators \( \mathcal{R}_k: \Lambda \to V_k \), such that 
\begin{equation}
    (\mathcal{R}_k \eta)|_\Gamma = \eta  \quad \forall \eta \in \Lambda.
\end{equation}

To express the interface condition in a compact form, we introduce the residual functionals \( r_k \in \Lambda' \), defined by
\begin{equation}
\langle r_k, \eta \rangle := a_k(u_k, \mathcal{R}_k \eta) - F_k(\mathcal{R}_k \eta), \quad \forall \eta \in \Lambda.
\end{equation}

The weak formulation seeks functions \( u_k \in V_k \), \(k=1,2\) such that:

\begin{equation}
\left\{
\begin{aligned} 
a_k(u_k, v_k^0) &= F_k(v_k^0) && \forall v_k^0 \in V_k^0, \\
u_1|_\Gamma &= u_2|_\Gamma, && \\
\langle r_1 + r_2, \eta \rangle &= 0, && \forall \eta \in \Lambda.
\end{aligned}
\right.
\label{eq:system}
\end{equation}

\subsection{Galerkin Formulation}

\begin{figure}[t]
    \centering
    \begin{subfigure}[b]{0.3\linewidth}
        \centering
        \includegraphics[width=\linewidth]{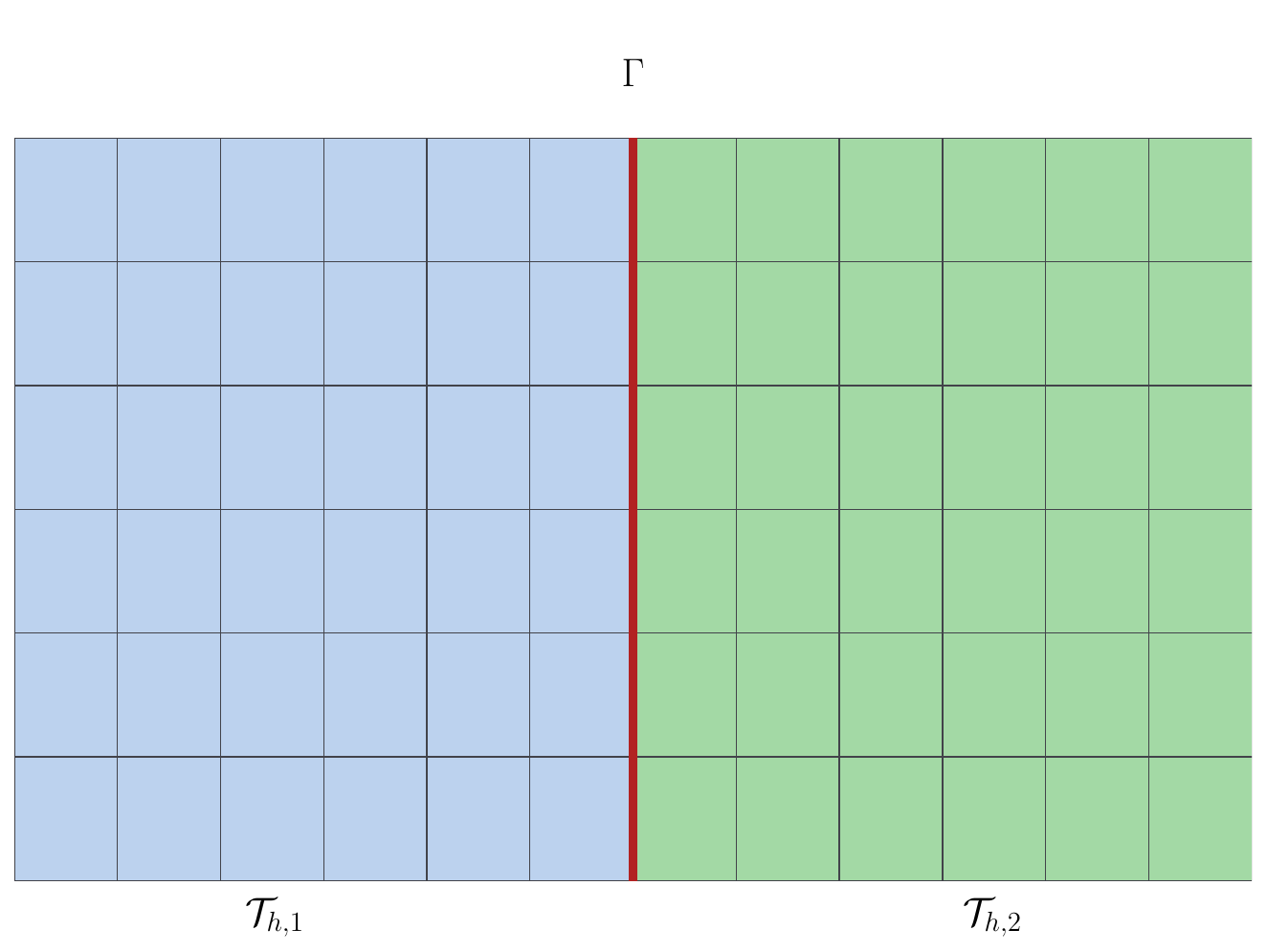}
        \caption{}
        \label{fig:1a}
    \end{subfigure}
    \begin{subfigure}[b]{0.3\linewidth}
        \centering
        \includegraphics[width=\linewidth]{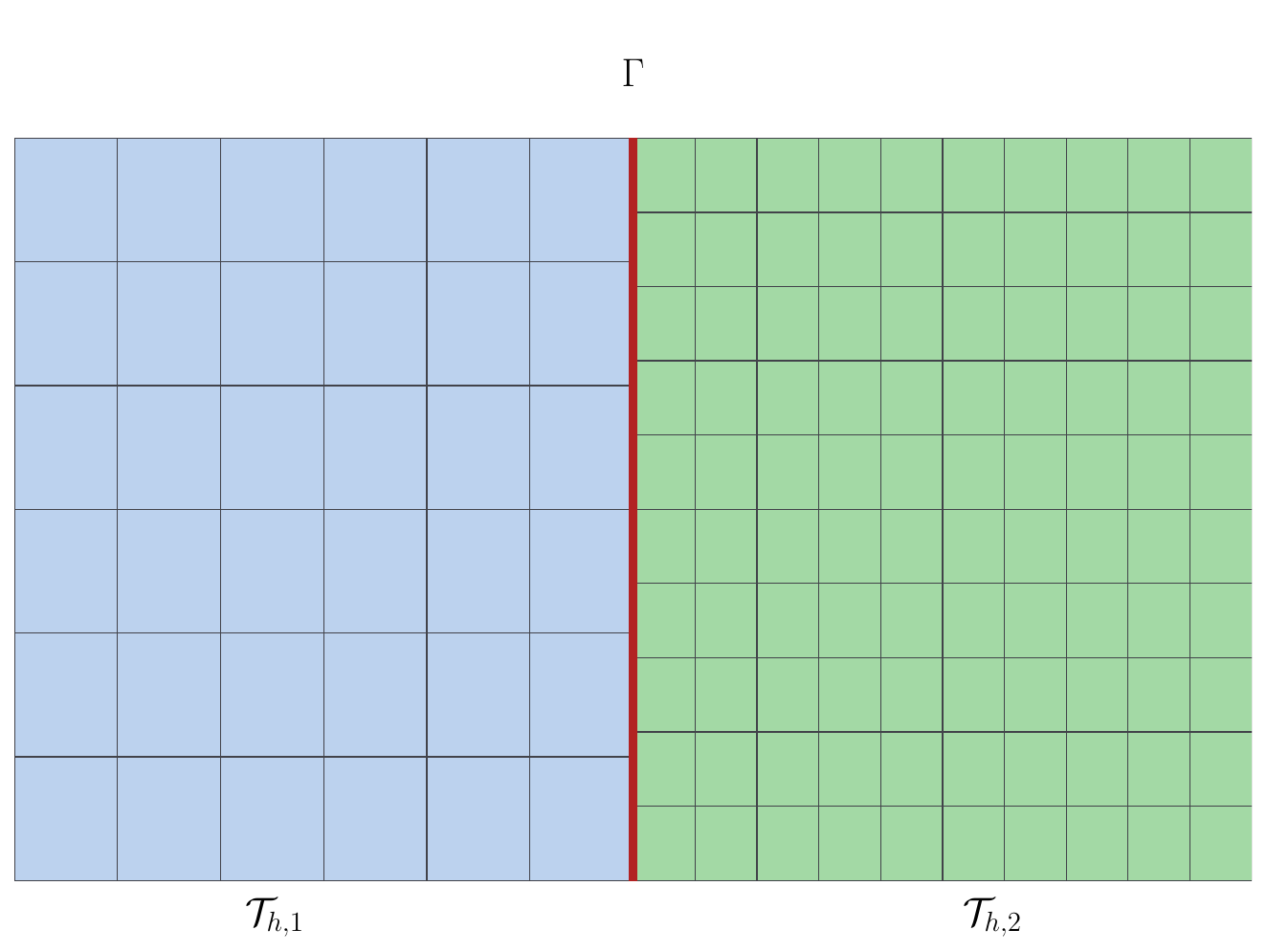}
        \caption{}
        \label{fig:1b}
    \end{subfigure}
    \begin{subfigure}[b]{0.38\linewidth}
        \centering
        \includegraphics[width=\linewidth]{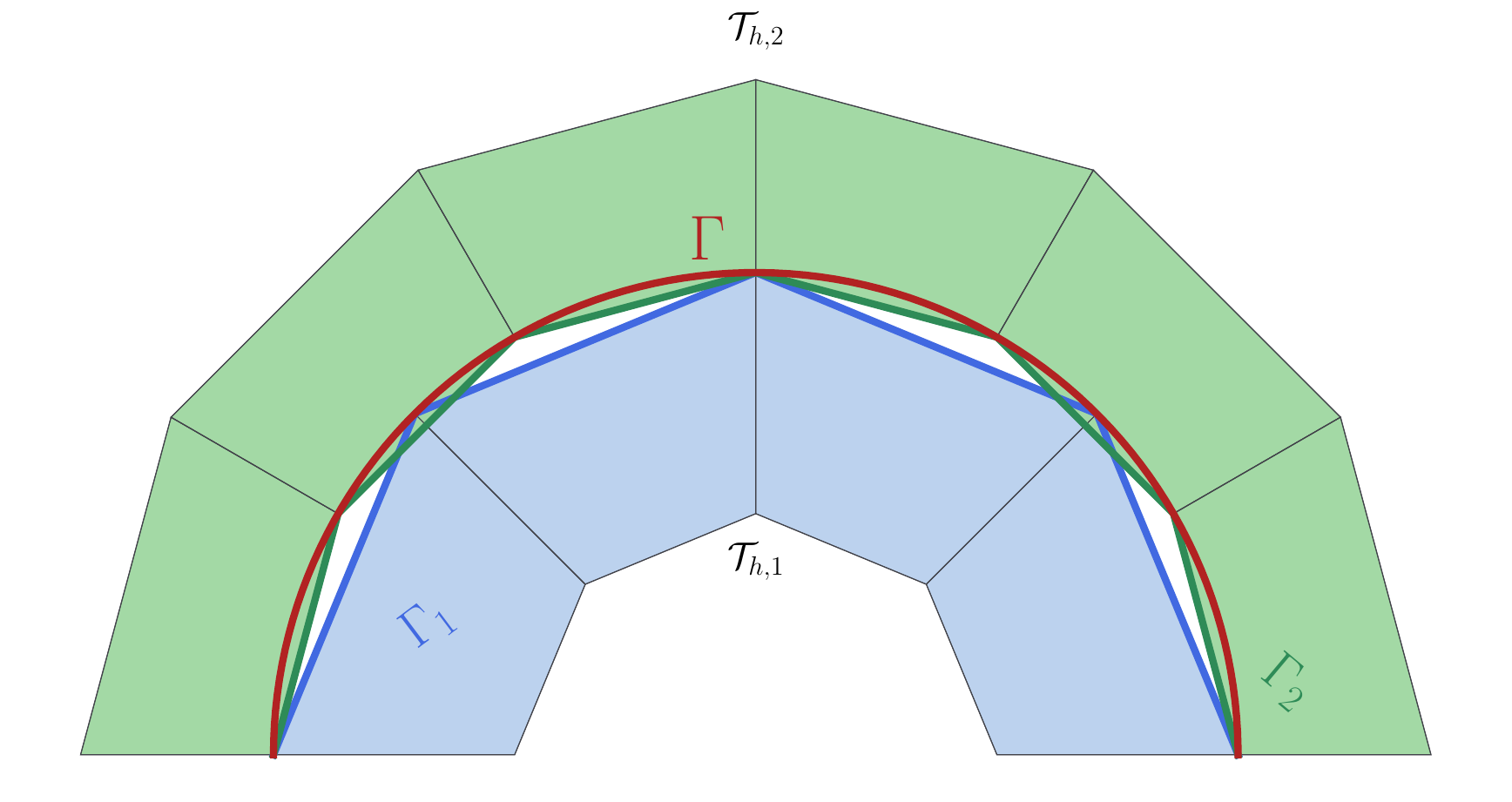}
        \caption{}
        \label{fig:1c}
    \end{subfigure}
    \caption{Comparison of conforming and non-conforming 
    interfaces: (a) conforming triangulations, (b) geometrically conforming interfaces, but non-conforming in their discretization
    (c) geometrically non-conforming interfaces.} 
    \label{fig:mesh_comparison}
\end{figure}
In order to derive the Galerkin formulation of the two-domain boundary value problem introduced in equation~\eqref{eq:system}, we begin by discretizing
each subdomain using meshes composed of either simplices or hexahedra (quadrilaterals in 2D). 

Two primary strategies can be adopted for constructing the discrete subdomain partitions, as illustrated in Figure~\ref{fig:mesh_comparison}. In the first configuration (Figure~\ref{fig:1a}), the triangulations \(\mathcal{T}_{1,h}\) and \(\mathcal{T}_{2,h}\) defined over the subdomains \(\Omega_1\) and \(\Omega_2\), respectively, are derived from a single global triangulation \(\mathcal{T}_h = \bigcup_m \mathcal{T}_m\) of the entire domain \(\Omega\). In this case, the interface \(\Gamma\) aligns with the mesh elements, ensuring that it does not intersect any element \(T \in \mathcal{T}_h\). As a result, the two subdomain meshes are said to be conforming on the interface, meaning they share identical edges or faces along \(\Gamma\).

In the alternative approach (Figure~\ref{fig:1b}), the triangulations \(\mathcal{T}_{1,h_1}\) and \(\mathcal{T}_{2,h_2}\) are generated independently for \(\Omega_1\) and \(\Omega_2\). In this setting, the subdomain meshes are non-conforming at the interface. This non-conformity may arise from differences in mesh sizes $h_1$ and $h_2$, differing polynomial degrees $p_1$ and $p_2$ used in the local finite element spaces, or simply from non-matching interface node coordinates. In this case we have \textit{discretization non-conformity}. Moreover, when the interface \(\Gamma\) is curved, see Fig. \ref{fig:1c}, a geometric mismatch between the discrete approximations of the subdomains may also occur. That is the case of \textit{geometric non-conformity}.

Each subdomain $\Omega_k$ is discretized with a mesh $\mathcal{T}_{k,h_k}$, consisting of either simplices or hexahedra. We denote by $\Gamma_k$ the internal boundary of $\Omega_k$, representing the discrete approximation of the interface as induced by the local triangulation. The finite element spaces over $\Omega_k$ are defined as follows:
\begin{equation}
\begin{array}{ll}
  X_{k,h_k} &= \{ v \in C^0(\overline{\Omega}_k) : v|_{T_m} \in Q_{p_k}, \ \forall T_m \in \mathcal{T}_{k,h_k} \}, \\
  V_{k,h_k} &= \{ v \in X_{k,h_k} : v = 0 \text{ on } \partial\Omega_{D,k} \}, \\
  V_{k,h_k}^0 &= \{ v \in V_{k,h_k} : v = 0 \text{ on } \Gamma_k \},
\end{array}
\end{equation}
where $Q_{p_k}$ denotes element-wise polynomial functions defined as compositions of reference polynomials with smooth, invertible geometric mappings to the physical elements.
We denote the trace spaces on $\Gamma$ as:
\begin{equation}
\begin{aligned}
  Y_{k,h_k} = \{ \lambda = v|_{\Gamma} : v \in X_{k,h_k} \} \\
  \Lambda_{k,h_k} = \{ \lambda = v|_{\Gamma} : v \in V_{k,h_k} \}.
\end{aligned}
\end{equation}
Additionally, we define the dimension of each space with the following notation:
\begin{equation}
\begin{aligned}
\overline{N}_k &=\operatorname{dim}(X_{k, h_k}), \\
N_k&=\operatorname{dim}(V_{k, h_k}), \\
N_k^0&=\operatorname{dim}(V_{k, h_k}^0), \\
n_k&=\operatorname{dim}(Y_{k, h_k}) .
\end{aligned}
\end{equation}
Notice that $\Lambda_{k,h_k}$ takes into account the Dirichlet boundary conditions, therefore if $\overline{\partial\Omega_D}\cap\overline{\partial\Gamma}=\emptyset$, then $\Lambda_{k,h_k}=Y_{k,h_k}$ and $n_k = \operatorname{dim}(\Lambda_{k, h_k}) = \operatorname{dim}(Y_{k,h_k})$, otherwise $n_k > \operatorname{dim}(\Lambda_{k,h_k})$ because the degrees of freedom associated with the nodes in $\overline{\partial\Omega_D}\cap\overline{\partial\Gamma}$ are eliminated in $\Lambda_{k,h_k}$.

Before proceeding with the derivation of the discrete formulation, we introduce the local interface mass matrix $M_{\Gamma_k} \in$ $\mathbb{R}^{{n}_k \times {n}_k}$ :
\begin{equation}\label{eq:mass}
\left(M_{\Gamma_k}\right)_{i, j}=\left(\mu_j^{(k)}, \mu_i^{(k)}\right)_{L^2\left(\Gamma_k\right)} \quad i, j=1, \ldots, {n}_k,\  k=1,2
\end{equation}
where $\mu_i^{(k)}$ for $i=1 \ldots {n}_k$ are the Lagrange basis functions of $Y_{k, h_k}$ built upon the set of nodes $\{\mathbf{x}^{(k)}_i\}_{i=1}^{n_k} \subset \Gamma_k$ (they are the restriction to $\Gamma_k$ of the volume Lagrange basis functions $\varphi_j^{(k)}\in X_{k, h_k}$ whose support includes $\Gamma_k$). 
The interface mass matrix $M_{\Gamma_k}$ and its inverse play the role of transfer matrices from the Lagrange basis of $Y_{k, h_k}$ to the dual basis of $Y_{k, h_k}^{\prime}$ and vice versa, respectively. Indeed, if we denote with $\left\{\Phi_i^{(k)}\right\}_{i=1}^{{n}_k}$ the canonical dual basis of $Y_{k, h_k}^{\prime}$, there holds that \cite{Brauchli1971}:
\begin{equation}
\Phi_i^{(k)}=\sum_{j=1}^{{n}_k}\left(M_{\Gamma_k}^{-1}\right)_{j i} \mu_j^{(k)}, \quad i=1, \ldots ., {n}_k, \quad k=1,2.
\end{equation}

Therefore, starting from the discrete residual $r_{k, h_k} \in Y_{k, h_k}^{\prime}$ written with respect to the dual basis, i.e.  $r_{k,h_k}(\mathbf x)=\sum_{i=1}^{n_k}r_i^{(k)}\Phi_i^{(k)}(\mathbf x)$, we obtain the expansion of $r_{k, h_k}$ with respect to the Lagrange basis:
\begin{equation}
\begin{aligned}
r_{k, h_k} =\sum_{j=1}^{{n}_k} z_j^{(k)} \mu_j^{(k)}(\mathbf{x}) \quad \mbox{with}\quad 
z_j^{(k)} =\sum_{i=1}^{{n}_k}\left(M_{\Gamma_k}^{-1}\right)_{j i} r_i^{(k)}.
\end{aligned}
\end{equation}

Here $r_i^{(k)}$ are the coefficients of the discrete residual expansion with respect to the dual basis functions. The last equation can be rewritten in matrix-vector form :
\begin{equation}
\mathbf{z}_{\overline{\Gamma}_k}=M_{\Gamma_k}^{-1} \mathbf{r}_{\overline{\Gamma}_k}.
\end{equation}

Due to the non-conforming nature of the meshes, the enforcement of interface conditions across $\Gamma$, i.e. $u_1|_\Gamma = u_2|_\Gamma,$ and $\langle r_1 + r_2, \eta \rangle = 0, \forall \eta \in \Lambda$, requires the introduction of interpolation operators. These operators transfer the trace and the weak derivative of the solution from one side of the interface to the other, enabling the imposition of continuity conditions in an approximate but consistent manner on $\Gamma_1$ and $\Gamma_2$.

\subsection{Intergrid Interpolation}

We denote by $\Pi_{12}$ and $\Pi_{21}$ two independent operators that exchange information between two discretizations on the interface $\Gamma$:
\begin{align}
    \Pi_{12}: \Lambda_{2,h_2} \rightarrow \Lambda_{1,h_1}, \quad 
    \Pi_{21}: \Lambda_{1,h_1} \rightarrow \Lambda_{2,h_2}.
\end{align}
For $k=1,2$, let $\left\{\mathbf{x}_i^{\Gamma_k}\right\}_{i=1}^{n_k}$ denote the set of nodes on $\Gamma_k$. We distinguish two configurations: when $\Gamma_1 = \Gamma_2 = \Gamma$ (geometric conformity) we may rely on \textit{Lagrange} interpolation, whereas when $\Gamma_1 \neq \Gamma_2$ (geometric non-conformity) we will resort to \textit{rescaled localized radial
basis function} (RL-RBF) interpolation \cite{deparis2014rescaled}.

\subsection{Lagrange intergrid interpolation}For a straight interface such that $\Gamma_1 = \Gamma_2 = \Gamma$, the interpolation \cite{Gervasio2018} operators correspond to the classical Lagrange interpolation, defined by:
\begin{equation}
    \begin{array}{lll}
\Pi_{12}^{\textbf{L}} \mu_{2, h_2}\left(\mathbf{x}_i^{\Gamma_1}\right) = \mu_{2, h_2}\left(\mathbf{x}_i^{\Gamma_1}\right) & i=1, \ldots, {n}_1, & \forall \mu_{2, h_2} \in Y_{2, h_2}, \\
\Pi_{21}^{\textbf{L}} \mu_{1, h_1}\left(\mathbf{x}_i^{\Gamma_2}\right) = \mu_{1, h_1}\left(\mathbf{x}_i^{\Gamma_2}\right) & i=1, \ldots, {n}_2, & \forall \mu_{1, h_1} \in Y_{1, h_1}.
\end{array}
\end{equation}
The (rectangular) matrices associated with $\Pi_{12}^{\textbf{L}}$ and $\Pi_{21}^{\textbf{L}}$ are, respectively, $R_{12}^{\textbf{L}} \in$ $\mathbb{R}^{{n}_1 \times {n}_2}$ and $R_{21}^{\textbf{L}} \in \mathbb{R}^{{n}_2 \times {n}_1}$ and they are defined by

\begin{equation}\label{eq:Lagrange_interpolation}
\begin{array}{lll}
\left(R_{12}^{\textbf{L}}\right)_{i j}=\mu_j^{(2)}\left(\mathbf{x}_i^{\Gamma_1}\right) & i=1, \ldots, {n}_1, j=1, \ldots, {n}_2,\\
\left(R_{21}^{\textbf{L}}\right)_{i j}=\mu_j^{(1)}\left(\mathbf{x}_i^{\Gamma_2}\right) & i=1, \ldots, {n}_2, j=1, \ldots, {n}_1, 
\end{array}
\end{equation}
where $\mu_j^{(k)}$ are the Lagrange basis functions of $Y_{k,h_k}$.

\subsubsection{RL-RBF intergrid interpolation}
If $\Gamma_1$ and $\Gamma_2$ are geometrically non-conforming,  $\Pi_{12}$ and $\Pi_{21}$ are defined as RL-RBF interpolation operators \cite{deparis2014rescaled}. More precisely, take a generic function $f:\mathbb{R}^d\rightarrow\mathbb{R}$, and let $f_i^{k}=f(\mathbf{x}_i^{\Gamma_k})$. Let
\begin{equation}\label{eq:Wendland}
\phi_i^{(k)}(\mathbf{x}) = \left(\max\left\{0,\,1-\frac{\|\mathbf{x}-\mathbf{x}_i^{\Gamma_k}\|}{r}\right\}\right)^{4}\left(1+4\frac{\|\mathbf{x}-\mathbf{x}_i^{\Gamma_k}\|}{r}\right) \qquad \forall \mathbf{x}\in\mathbb R^d
\end{equation}
be the locally supported $C^2$-Wendland basis function centered at $\mathbf{x}_i^{\Gamma_k}$, with support radius $r > 0$. 
We start defining the RBF interpolant operator. The RBF interpolant of $f$ with support points $\{\mathbf{x}_j^{\Gamma_k}\}$ is a function $\Pi^\mathbf{RBF}_{f,k}:\mathbb{R}^d\rightarrow\mathbb{R}$ of the form
\begin{equation}
    \Pi^\mathbf{RBF}_{f,k}(\mathbf{x}) =\sum_{j=1}^{n_k} \gamma_j {\phi}_j^{(k)}(\mathbf{x}).
\end{equation}
It is a linear combination of the radial basis functions centered at the support points $\mathbf x_j^{\Gamma_k}$ and
the coefficients $\gamma_j$ are determined by imposing the interpolation condition:
\begin{equation}
    \Pi^\mathbf{RBF}_{f,k}(\mathbf{x}_i^{\Gamma_k}) =f_i^{k}.
\end{equation}This gives rise to the linear system:
\begin{equation}
\Phi_{kk} \boldsymbol\gamma=\mathbf{f}^{k}
\end{equation}
where $\Phi_{kk} \in \mathbb{R}^{n_k \times n_k}$ is a matrix whose entries are $
\left(\Phi_{kk}\right)_{ij}=\phi_j^{(k)}(\mathbf{x}_i^{\Gamma_k}) $, while $\boldsymbol{\gamma}=\left(\gamma_1, \gamma_2, \ldots, \gamma_{n_k}\right)^T \in \mathbb{R}^{n_k}$ and $\mathbf{f}^{k}=\left(f_1^{k}, f_2^{k}, \ldots, f_{n_k}^{k}\right)^T \in \mathbb{R}^{n_k}$. Assume now that the interpolant must be evaluated on the set of points $\left\{\mathbf{x}_i^{\Gamma_l}\right\}_{i=1}^{n_l}$. Let $f_{i,RBF}^{l}=\Pi^{\textbf{RBF}}_{f,k}\left(\mathbf{x}_i^{\Gamma_l}\right)$. There holds, for all $i=1,2, \ldots, n_l$

\begin{equation}
f_{i,RBF}^{l}=\sum_{j=1}^{n_k} \gamma_j {\phi}_j^{(k)}(\mathbf{x}_i^{\Gamma_l}),
\end{equation}
leading to
\begin{equation}
    \mathbf{f}_{RBF}^l = \Phi_{lk}\boldsymbol \gamma=\Phi_{lk}\Phi_{kk}^{-1}\mathbf{f}^k,
\end{equation}
where $\mathbf{f}_{RBF}^l = \left( f_{1,RBF}^{l}, f_{2,RBF}^{l}, \ldots, f_{n_l,RBF}^{l}\right)^T \in \mathbb{R}^{n_l}$ and
\begin{equation}
    \left(\Phi_{l k}\right)_{i j}={\phi}_j^{(k)}\left(\mathbf{x}_i^{\left(\Gamma_l\right)}\right) \quad \text { for } k,\ l \in\{1,2\},\  i=1, \ldots, n_l,\ j=1, \ldots, n_k.
\end{equation}
As discussed in \cite{deparis2014rescaled}, the RBF interpolation procedure described above may yield large oscillations in the interpolant and is very sensitive to the choice of the interpolation radius. To avoid this issue, we consider the following rescaled interpolant, introduced in \cite{deparis2014rescaled}:
\begin{equation}
    \Pi_{f,k}^\mathbf{RL-RBF}=\frac{\Pi_{f,k}^\mathbf{RBF}(\mathbf{x})}{\Pi_{g,k}^\mathbf{RBF}(\mathbf{x})},
\end{equation}
where $g(\mathbf{x})=1$.
At this point, we can define the inter-grid interpolation operators:
\begin{align}
&\begin{array}{lll}
\Pi_{12}^\mathbf{R L} \mu_{2, h_2}\left(\mathbf{x}_i^{\Gamma_1}\right)=\Pi^\mathbf{R L-R B F}_{\mu_{2, h_2},2}\left(\mathbf{x}_i^{\Gamma_1}\right) & i=1, \ldots, {n}_1, & \forall \mu_{2, h_2} \in Y_{2, h_2}, \\
\Pi_{21}^\mathbf{R L} \mu_{1, h_1}\left(\mathbf{x}_i^{\Gamma_2}\right)=\Pi^\mathbf{R L-R B F}_{\mu_{1, h_1},1}\left(\mathbf{x}_i^{\Gamma_2}\right) & i=1, \ldots, {n}_2, & \forall \mu_{1, h_1} \in Y_{1, h_1} .
\end{array}
\end{align}

The interpolation matrices associated with $\Pi_{12}$ and $\Pi_{21}$, denoted respectively by $R_{12} \in \mathbb{R}^{n_1 \times n_2}$ and $R_{21} \in \mathbb{R}^{n_2 \times n_1}$, are defined as:
\begin{align}\label{eq:interp}
&\begin{array}{ll}
\left(R_{12}\right)_{i j}=\frac{\left(\Phi_{12} \Phi_{22}^{-1}\right)_{i j}}{\left(\Phi_{12} \Phi_{22}^{-1} \mathbf{1} \right)_i} & i=1, \ldots, {n}_1,\ j=1, \ldots, n_2 \\
\left(R_{21}\right)_{i j}=\frac{\left(\Phi_{21} \Phi_{11}^{-1}\right)_{i j}}{\left(\Phi_{21} \Phi_{11}^{-1} \mathbf{1}\right)_i} & i=1, \ldots, {n}_2,\ j=1, \ldots, n_1
\end{array}
\end{align}
where $\mathbf{1}$ is the column vector of ones.

\subsection{Weak formulation}
The discrete weak formulation of \textsc{Internodes} for problem \eqref{eq:system} reads: find $u_{1,h_1} \in X_{1,h_1}$ with $u_{1,h_1} = 0$ on $\partial \Omega_{D,1}$, and $u_{2,h_2} \in X_{2,h_2}$ with $u_{2,h_2} = 0$ on $\partial \Omega_{D,2}$, such that:
\begin{equation}
\left\{
\begin{aligned}
a_k\left(u_{k,h_k}, v_{k,h_k}\right) &= F_k\left(v_{k,h_k}\right) &\quad \forall v_{k,h_k} \in V_{k,h_k}^0,\; k=1,2, \\
u_{2,h_2} &= \Pi_{21} u_{1,h_1} &\quad \text{on } \Gamma_2, \\
\left(r_u\right)_{1,h_1} + \Pi_{12} \left(r_u\right)_{2,h_2} &= 0 &\quad \text{on } \Gamma_1.
\end{aligned}
\right.
\end{equation}

In this formulation, the subdomains $\Omega_1$ and $\Omega_2$ play distinct roles. The Dirichlet trace is interpolated from $\Gamma_1$ to $\Gamma_2$, while the residual is interpolated from $\Gamma_2$ to $\Gamma_1$. Therefore, using MORTAR terminology, $\Omega_1$ is referred to as the master subdomain and $\Omega_2$ as the slave subdomain. Typically, the master is selected as the subdomain where a finer mesh is employed to maximize the accuracy of the interpolation \cite{Gervasio2018}.

\subsubsection{Algebraic formulation}
Let $\{\varphi_i^{(k)}\}_{i=1}^{\overline{N}_k}$ denote the volume Lagrange basis functions associated with the finite element space $X_{k, h_k}$. We introduce the following index sets:
\begin{equation}
\begin{aligned}
\mathcal{I}_{\overline{\Omega}_k} &= \{1, \ldots, \overline{N}_k\}, \\
\mathcal{I}_k &= \left\{ i \in \mathcal{I}_{\overline{\Omega}_k} \;\middle|\; \mathbf{x}_i \in \overline{\Omega}_k \setminus (\overline{\Gamma}_k\cup\overline{\partial\Omega_{D,k}})\right\}, \\
\mathcal{I}_{\Gamma_k} &= \left\{ i \in \mathcal{I}_{\overline{\Omega}_k} \;\middle|\; \mathbf{x}_i \in \overline{\Gamma}_k \right\}.
\end{aligned}
\end{equation}

The local stiffness matrices $A^{(k)} \in \mathbb{R}^{\overline{N}_k \times \overline{N}_k}$, for $k=1,2$, are defined by
\begin{equation}
A^{(k)}_{ij} = a_k\big( \varphi_j^{(k)}, \varphi_i^{(k)} \big), \quad \text{for } i, j \in \mathcal{I}_{\overline{\Omega}_k}.
\end{equation}
We extract the following submatrices from $A^{(k)}$:
\begin{equation}\label{eq:matrices}
\begin{aligned}
A_{k,k} &= A^{(k)}(\mathcal{I}_k, \mathcal{I}_k), \\
A_{\overline{\Gamma}_k, \overline{\Gamma}_k} &= A^{(k)}(\mathcal{I}_{\overline{\Gamma}_k}, \mathcal{I}_{\overline{\Gamma}_k}), \\
A_{k, \overline{\Gamma}_k} &= A^{(k)}(\mathcal{I}_k, \mathcal{I}_{\overline{\Gamma}_k}), \\
A_{\overline{\Gamma}_k, k} &= A^{(k)}(\mathcal{I}_{\overline{\Gamma}_k}, \mathcal{I}_k).
\end{aligned}
\end{equation}
The global load and solution vectors are defined as
\begin{equation}
\mathbf{f}^{(k)} = \left[ F_k\left( \varphi_i^{(k)} \right) \right]_{i \in \mathcal{I}_{\overline{\Omega}_k}}, \quad 
\mathbf{u}^{(k)} = \left[ u_{k,h_k} \left( \mathbf{x}_i^{(k)} \right) \right]_{i \in \mathcal{I}_{\overline{\Omega}_k}}.
\end{equation}
We isolate the internal and interface components:
\begin{equation}\label{eq:vectors}
\begin{aligned}
\mathbf{f}_k &= \mathbf{f}^{(k)}(\mathcal{I}_k), & \quad \mathbf{f}_{\overline{\Gamma}_k} &= \mathbf{f}^{(k)}(\mathcal{I}_{\overline{\Gamma}_k}), \\
\mathbf{u}_k &= \mathbf{u}^{(k)}(\mathcal{I}_k), & \quad \mathbf{u}_{\overline{\Gamma}_k} &= \mathbf{u}^{(k)}(\mathcal{I}_{\overline{\Gamma}_k}).
\end{aligned}
\end{equation}
Additionally, we define the interface residual and Dirichlet data vectors as
\begin{equation}
\begin{aligned}
\mathbf{r}_{\overline{\Gamma}_k} &= \left[ \left( r_u^{(k)} \right)_i \right]_{i \in \mathcal{I}_{\overline{\Gamma}_k}}, 
%\\\mathbf{g}_{D_k} &= \left[ g_D \left( \mathbf{x}_i^{(k)} \right) \right]_{i \in \mathcal{I}_{D_k}}.
\end{aligned}
\end{equation}
The interface residual vector $\mathbf{r}_{\overline{\Gamma}_k}$ can be computed via
\begin{equation}
\mathbf{r}_{\overline{\Gamma}_k} = A_{\overline{\Gamma}_k, \overline{\Gamma}_k} \, \mathbf{u}_{\overline{\Gamma}_k} + A_{\overline{\Gamma}_k, k} \, \mathbf{u}_k - \mathbf{f}_{\overline{\Gamma}_k}.
\end{equation}
The intergrid interpolation matrices are defined by
\begin{equation}\label{eq:interg}
Q_{21} = R_{21}, \qquad Q_{12} = M_{\Gamma_1} R_{12} M_{\Gamma_2}^{-1},
\end{equation}
so that the algebraic counterpart of the constraint $u_{2,h_2} = \Pi_{21} u_{1,h_1}$ on $\Gamma_2$ becomes
\begin{equation}
\mathbf{u}_{\overline\Gamma_2} = Q_{21} \, \mathbf{u}_{\overline\Gamma_1}.
\end{equation}
Similarly, the residual compatibility condition translates algebraically into
\begin{equation}
\mathbf{z}_{\overline{\Gamma}_1} + R_{12} \, \mathbf{z}_{\overline{\Gamma}_2} = \mathbf{0}, \quad \text{or equivalently,} \quad
\mathbf{r}_{\overline{\Gamma}_1} + Q_{12} \, \mathbf{r}_{\overline{\Gamma}_2} = \mathbf{0}.
\end{equation}
The global coupled algebraic system thus takes the form
\begin{equation}
\label{eq:discrete}
\begin{bmatrix}
A_{1,1} & A_{1,\overline{\Gamma}_1} & 0 \\
A_{\overline{\Gamma}_1,1} & A_{\overline{\Gamma}_1,\overline{\Gamma}_1} + Q_{12} A_{\overline{\Gamma}_2,\overline{\Gamma}_2} Q_{21} & Q_{12} A_{\overline{\Gamma}_2,2} \\
0 & A_{2,\overline{\Gamma}_2} Q_{21} & A_{2,2}
\end{bmatrix}
\begin{bmatrix}
\mathbf{u}_1 \\
\mathbf{u}_{\overline{\Gamma}_1} \\
\mathbf{u}_2
\end{bmatrix}
=
\begin{bmatrix}
\mathbf{f}_1 \\
\mathbf{f}_{\overline{\Gamma}_1} + Q_{12} \mathbf{f}_{\overline{\Gamma}_2} \\
\mathbf{f}_2
\end{bmatrix}.
\end{equation}
We remind the reader that this formulation is valid when $\overline{\partial\Omega_D}\cap\overline{\Gamma}=\emptyset$ and we refer to \cite[Sect 6.1]{Gervasio2018} whenever $\overline{\partial\Omega_D}\cap\overline{\Gamma}\neq\emptyset$.

The system (\ref{eq:discrete}) is never assembled. Instead, we build the Schur complement system with respect to the master interface degrees of freedom $\mathbf u_{\overline\Gamma_1}$. The Schur complement system reads as
\begin{equation}\label{eq:schur}
    S\boldsymbol\lambda=\boldsymbol\chi
\end{equation}
where $\boldsymbol\lambda=\mathbf u_{\overline\Gamma_1}$, and
\begin{eqnarray*}
\begin{array}{ll}
S=S_1+Q_{12}S_2Q_{21}, & \boldsymbol\chi=\boldsymbol\chi_1+Q_{12}\boldsymbol\chi_2,\\[1mm]
S_k=A_{\overline\Gamma_k,\overline\Gamma_k}-A_{\overline\Gamma_k,k}A_{k,k}^{-1}A_{k,\overline\Gamma_k}, & \boldsymbol\chi_k=\mathbf f_{\overline \Gamma_k}-A_{\overline\Gamma_k,k}A_{k,k}^{-1}\mathbf f_k, \qquad k=1,2.
\end{array}
\end{eqnarray*}

Solving the Schur complement system (\ref{eq:schur}) instead of the original system (\ref{eq:discrete}) is advantageous because the condition number of the matrix $S$ increases less than that of the matrix in (\ref{eq:discrete}) with respect to the number of degrees of freedom.

Notice that, although the differential operator is symmetric, systems (\ref{eq:discrete}) and (\ref{eq:schur}) are not, because the matrix $Q_{12}$ is not the transpose of $Q_{21}$. Thus, we solve (\ref{eq:schur}) by the preconditioned GMRES algorithm~\cite{saad1986gmres}. The preconditioner is inspired by the Dirichlet-Neumann method \cite{Marini1989}. The Schur complement system is solved without explicitly forming $S$; instead, a matrix-free matrix-vector multiplication is implemented.  We refer to Sect. \ref{sec:SchurEq} for the implementation aspects.
%%%%%%%%%%%%%%%%%%%%%%%%%%%%%%%%%%%%%%%%%%%%%%%%%%%%%%%%%%%%%%%%%%%%%%%%%%%%%%%%%

%%%%%%%%%%%%%%%%%%%%%%%%%%%%%%%%%%%%%%%%%%%%%%%%%%%%%%%%%%%%%%%%%%%%%%%%%%%%%%%%%
\section{Solution algorithm and parallel implementation}
\label{sec:algorithm}

\begin{algorithm}[t]
\caption{INTERNODES algorithm}\label{algo:1}
\begin{algorithmic}[1]
\State Build the local stiffness matrices $A_{k,k}$, $A_{k,\overline\Gamma_k}$, $A_{\overline\Gamma_k,\overline\Gamma_k}$, and $A_{\overline\Gamma_k,k}$ (see \eqref{eq:matrices}).
\State Build the right-hand sides $\mathbf{f}_k$ and $\mathbf{f}_{\overline\Gamma_k}$ for $k=1,2$ (see \eqref{eq:vectors}).
\State Build the local interface mass matrices $M_{\Gamma_k}$ for $k=1,2$ (see \eqref{eq:mass}).
\State Build the interpolation matrices $R_{21}$ and $R_{12}$ (see \eqref{eq:interp} and \eqref{eq:Lagrange_interpolation}), and $Q_{21}$ and $Q_{12}$ (see \eqref{eq:interg}). Only the interface node coordinates are needed in this step.
\State Solve the global system \eqref{eq:discrete} by a Schur complement strategy with respect to the master interface degrees of freedom $\mathbf u_{\overline \Gamma_1}$.
\end{algorithmic}
\end{algorithm}

\begin{figure}[t]
    \centering
    % Overview of the main components of the INTERNodes library.
% Redesign of the old lib_comp.png (flat, color-coded component-diagram
% style; matches the rtree_mesh_schematic_clean.png house style used
% elsewhere in this paper in spirit, with light color-coding per group).
%
% Requires in the preamble (all already loaded in main.tex except calc/fit/backgrounds):
%   \usepackage{tikz}
%   \usetikzlibrary{arrows.meta,positioning,fit,backgrounds,calc}
%
% NOTE: the top box below is a PLACEHOLDER for the user-facing entry point
% (the old figure had "main"/"CoreModel", neither of which appears anywhere
% in the current text) -- replace with the real class/driver name.
% "EllipticProblem" is shown as one representative SubProblem specialization
% (per Filippo's request); swap in the real class name if different, or add
% further rows the same way if more than one specialization should be shown.

\definecolor{probDark}{HTML}{1F4E79}
\definecolor{probLight}{HTML}{EAF1F8}
\definecolor{ifaceDark}{HTML}{B36B00}
\definecolor{ifaceLight}{HTML}{FBF0DE}
\definecolor{solvDark}{HTML}{157A5D}
\definecolor{solvLight}{HTML}{E4F5EF}

\begin{tikzpicture}[
  font=\normalsize,
  >={Latex[length=2.2mm,width=1.6mm]},
  every node/.style={align=center},
  header/.style={font=\bfseries\small, text=white, inner sep=3pt, rounded corners=1pt, anchor=west},
  cls/.style={draw=black!55, thick, fill=white, rounded corners=1pt,
              minimum width=3.7cm, minimum height=0.85cm, font=\itshape\small,
              inner sep=2pt},
  role/.style={draw=black!70, thick, fill=black!85, text=white,
               rounded corners=1pt, minimum width=3.7cm, minimum height=0.9cm,
               font=\bfseries\small},
  note/.style={font=\scriptsize, text=black!55},
  lbl/.style={font=\scriptsize\itshape}
]

%% ================= Problem classes (left column) =================
\node[role] (driver) {User application};
\node[cls, draw=probDark, below=1.5cm of driver] (mdp) {MultiDomainProblem};
\node[cls, draw=probDark, below=6mm of mdp] (sp) {SubProblem};
\node[cls, draw=probDark, dashed, below=6mm of sp] (elliptic) {EllipticProblem};
\node[note, below=1mm of elliptic] (moremodels) {(+ other PDE-specific specializations)};

\begin{pgfonlayer}{background}
\node[fill=probLight, draw=probDark, thick, rounded corners=2pt,
      fit=(mdp)(sp)(elliptic)(moremodels), inner xsep=7mm, inner ysep=6mm] (probbg) {};
\end{pgfonlayer}
\node[header, fill=probDark] at ($(probbg.north west)+(3mm,0)$) {Problem\\components};

%% ================= Interface handlers (top right) =================
\node[cls, draw=ifaceDark, right=5.4cm of mdp] (idh) {InterfaceDoFHandler};
\node[cls, draw=ifaceDark, below=14mm of idh] (irbf) {InterfaceRBFDoFHandler};

\begin{pgfonlayer}{background}
\node[fill=ifaceLight, draw=ifaceDark, thick, rounded corners=2pt,
      fit=(idh)(irbf), inner xsep=7mm, inner ysep=6mm] (ifbg) {};
\end{pgfonlayer}
\node[header, fill=ifaceDark] at ($(ifbg.north west)+(3mm,0)$) {Interface\\handlers};

%% ================= Solver components (bottom right) =================
\node[cls, draw=solvDark, below=32mm of irbf] (schur) {InternodesSchurComplement};
\node[cls, draw=solvDark, below=6mm of schur] (prec) {SchurPreconditioner};

\begin{pgfonlayer}{background}
\node[fill=solvLight, draw=solvDark, thick, rounded corners=2pt,
      fit=(schur)(prec), inner xsep=7mm, inner ysep=6mm] (sobg) {};
\end{pgfonlayer}
\node[header, fill=solvDark] at ($(sobg.north west)+(3mm,0)$) {Solver\\components};

%% ================= Relations =================

% driver -> MultiDomainProblem  (defines: user supplies geometry, BCs, and physics)
\draw[->, thick] (driver.south) -- (mdp.north);
\node[lbl, anchor=west, xshift=1mm] at ($(driver.south)!0.25!(mdp.north)$) {defines};

% MultiDomainProblem -> SubProblem  (owns / association)
\draw[->, thick] (mdp.south) -- (sp.north);
\node[lbl, anchor=west, xshift=1mm] at ($(mdp.south)!0.5!(sp.north)$) {owns};

% EllipticProblem -> SubProblem  (UML generalization: hollow triangle points to the parent)
\draw[-{Triangle[open,length=3mm,width=2.4mm]}, thick] (elliptic.north) -- (sp.south);

% MultiDomainProblem -> Interface handlers  ("builds transfer operators")
% (jogs further out than t2 below, so its horizontal run sits clear of t2's trunk)
\coordinate (t1) at ($(mdp.east)+(1.6,0)$);
\coordinate (t1v) at (ifbg.west -| t1);
\draw[->, thick] (mdp.east) -- (t1) -- (t1v) -- (ifbg.west);
\node[lbl, anchor=north, yshift=-2mm] at ($(t1v)!0.5!(ifbg.west)$) {builds transfer\\operators};

% MultiDomainProblem -> Solver components  ("interfaces with")
% (jogs close to the group border, well left of t1's trunk and of the label above)
\coordinate (t2) at ($(mdp.east)+(0.7,0)$);
\coordinate (t2v) at (sobg.west -| t2);
\draw[->, thick] (mdp.east) -- (t2) -- (t2v) -- (sobg.west);
\node[lbl, anchor=north, yshift=-1mm] at ($(t2v)!0.5!(sobg.west)$) {interfaces with};

% Interface handlers -> Solver components (label omitted: redundant with "builds transfer operators" above)
\draw[->, thick, shorten >=1.5mm] (ifbg.south) -- ($(sobg.north)-(0,0.15)$);

\end{tikzpicture}
    \caption{Overview of the main components of the \textsc{Internodes} library.}
    \label{fig:lib_comp}
\end{figure}
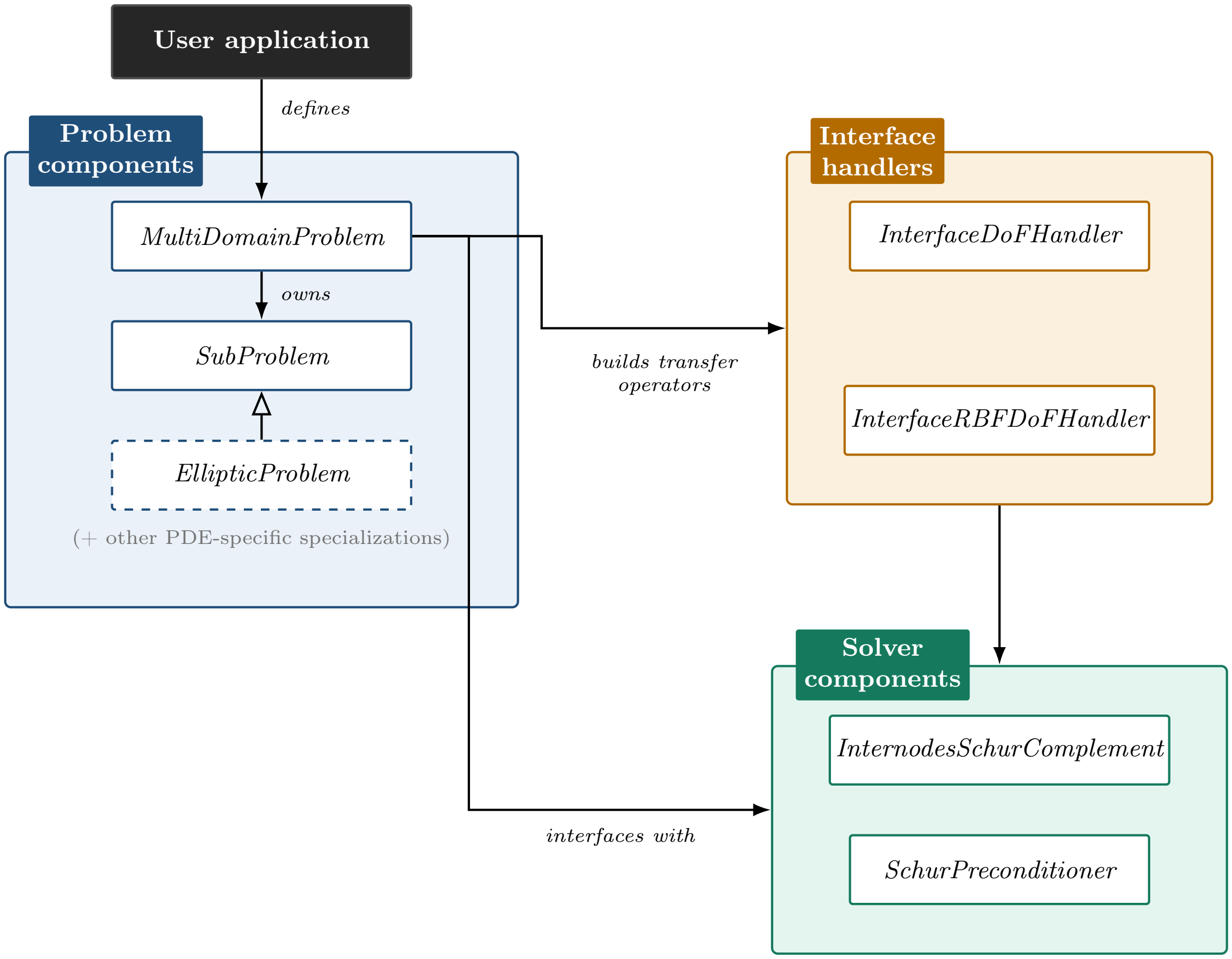

In this section, we describe the main ingredients of the parallel implementation of \textsc{Internodes} for problems on non-conforming domains. 
The overall procedure is summarized in Algorithm~\ref{algo:1}. 
The implementation is a standalone \textsc{C++} code built on top of \dealII{.II} and Trilinos~\cite{heroux2005trilinos}, with some components derived from \lifex{x}~\cite{africa2022lifex}. For clarity, we distinguish between the assembly phase, which includes the construction of the local subdomain operators and of the interface transfer operators, and the solution phase, in which the coupled problem is solved by a preconditioned Schur complement strategy.
Figure~\ref{fig:lib_comp} gives an overview of the main components of the \textsc{Internodes} library and how they interact.

\begin{itemize}
    \item \textit{Problem classes.} A \texttt{SubProblem} object represents a single subdomain: it owns the local triangulation, finite element space, DoF handler, distributed vectors and matrices, and boundary conditions, and it stores the information needed to separate internal and interface degrees of freedom in the local algebraic system. Problem-specific PDE models (e.g., \texttt{EllipticProblem}) are implemented as \texttt{SubProblem} specializations. The \texttt{MultiDomainProblem} class coordinates two \texttt{SubProblem} instances, assigning the master/slave roles and orchestrating the interface handlers and solver components described below.

    \item \textit{Interface DoF handlers.} Interface-related tasks are delegated to two dedicated handler classes: \\
    \texttt{InterfaceDoFHandler}, which builds the Lagrange interpolation operators~\eqref{eq:Lagrange_interpolation} for geometrically conforming interfaces, and \texttt{InterfaceRBFDoFHandler}, which builds the RBF-based interpolation operators~\eqref{eq:interp} for non-conforming interfaces. Both classes identify the interface DoFs and support points and assemble the local interface mass matrices.

    \item \textit{Numerical solver.} The coupled system~\eqref{eq:discrete} is never assembled explicitly; instead, the Schur complement system~\eqref{eq:schur} with respect to the master interface DoFs is solved in a matrix-free way by \texttt{InternodesSchurComplement}, together with the Dirichlet-Neumann-type preconditioner implemented in \texttt{SchurPreconditioner}. Keeping the solver independent of the PDE model allows the same coupling infrastructure to be reused across problems.
\end{itemize}

\subsection{Assembly phase}

The assembly phase comprises the construction of the local algebraic operators on each subdomain and of the transfer operators across the non-conforming interface. Since these tasks determine the algebraic structure of the coupled problem, they also define the data layout used in the parallel implementation.

\subsubsection{Assembly of the local subdomain operators}
\label{sec:parallelmethod}

For each subdomain, the assembly phase starts from the construction of the local algebraic operators associated with the finite element discretization. Each subdomain problem encapsulates the local variational formulation on one component of the decomposition. It manages mesh data, degree-of-freedom (DoF) enumeration, local assembly of matrices and vectors, and the imposition of boundary conditions. Parallelism is handled through the distributed-memory capabilities of \texttt{deal.II}, Trilinos, and \texttt{p4est}. The main implementation steps are the following:
\begin{itemize}
    \item \textit{Mesh partitioning.} For each subdomain $k$, a triangulation $\mathcal{T}_h^k$ is either generated procedurally or imported from file, and then partitioned across MPI processes (with p4est~\cite{burstedde2011p4est} for hexahedral meshes). 
    \item \textit{DoF handling.} The finite element space is defined through the standard \texttt{deal.II} infrastructure, and locally owned and locally relevant DoFs are extracted on each process. The DoF enumeration and partitioning determine the portions of the domain assigned to each processor, as well as the communication pattern required for assembly and interface coupling. Locally owned DoFs are those for which a process performs assembly and stores values, while locally relevant DoFs include the additional indices needed for local operator evaluation and inter-process communication.
    \item \textit{Assembly of local operators.} The matrices and right-hand sides associated with each subdomain are assembled over locally owned cells, together with the corresponding interface blocks. The internal block $A_{k,k}$ is preconditioned by algebraic multigrid~\cite{gee2006ml}, while the interface blocks are used to form the Schur complement operator. The local-to-global assembly is summarized in Algorithm~\ref{algo:stiffness-assembly}.
\end{itemize}

At the algebraic level, the two subdomains are assigned the roles of master and slave, consistently with the \textsc{Internodes} formulation. The trace is transferred across the interface from the master to the slave domain, while the residual is transferred from the slave to the master. This determines the construction of the coupling operators as described below.

\begin{algorithm}[t]
\caption{Assembly of Subdomain Stiffness Matrix}
\label{algo:stiffness-assembly}
\begin{algorithmic}[1]
\State \textbf{Input:} Mesh $\mathcal{T}_h^{\text{owned}}$, finite element basis $\{\varphi_i\}$, quadrature rule $\{x_q,\omega_q\}$, forcing function $f$, Neumann data $g_N$
\State \textbf{Output:} Local subdomain matrix $A$, right-hand side vector $\mathbf f$
\For{each cell $K$ in $\mathcal{T}_h^{\text{owned}}$}
    \State Evaluate the shape functions $\varphi_i$, their gradients, and the quadrature weights $\omega_q\,|J_K(x_q)|$ at the quadrature points of $K$
    \State Initialize local matrix $A^K \gets 0$, local vector $\mathbf f^K \gets 0$
    \For{each quadrature point $q$}
        \For{each test function $\varphi_i$}
            \For{each trial function $\varphi_j$}
                \State $A^K_{i,j} \mathrel{+}= \big(\nabla \varphi_i(x_q)\cdot\nabla \varphi_j(x_q){}+\varphi_i(x_q)\, \varphi_j(x_q)\big)\cdot \omega_q\,|J_K(x_q)|$
            \EndFor
            \State $\mathbf f^K_i \mathrel{+}= f(x_q)\cdot \varphi_i(x_q)\cdot \omega_q\,|J_K(x_q)|$
        \EndFor
    \EndFor
    \For{each boundary face $F$ of $K$ with Neumann condition}
        \State Evaluate the face shape functions and the face quadrature weights $\omega_{q_f}\,|J_F(x_{q_f})|$ on $F$
        \For{each face quadrature point $q_f$}
            \For{each test function $\varphi_i$}
                \State $\mathbf f^K_i \mathrel{+}= g_N(x_{q_f})\cdot \varphi_i(x_{q_f})\cdot \omega_{q_f}\,|J_F(x_{q_f})|$
            \EndFor
        \EndFor
    \EndFor
    \State Add the local contributions $A^K$, $\mathbf f^K$ into the global matrix $A$ and vector $\mathbf f$, enforcing boundary and constraint conditions
\EndFor
\State Synchronize processors
\State Extract the blocks $A_{k,k}$, $A_{k,\overline\Gamma_k}$, $A_{\overline\Gamma_k,k}$, $A_{\overline\Gamma_k,\overline\Gamma_k}$ associated with internal and interface DoFs
\end{algorithmic}
\end{algorithm}

\subsubsection{Assembly of the interpolation operators}

After the local subdomain operators have been assembled, the interface degrees of freedom, the corresponding support points, 
and the local interface mass matrices are extracted on each side of the interface. These quantities are local and do not 
depend on the other subdomains. They provide the algebraic ingredients needed to define the transfer operators. In parallel, 
they are distributed according to the partitioning of the underlying subdomain meshes. As a consequence, only the processes 
owning interface cells participate directly in the construction and application of the interpolation operators.

For geometrically conforming interfaces, transfer operators are built by Lagrange interpolation. For each destination point 
(for instance, on the interface $\Gamma_2$), the algorithm locates the source cell in $\mathcal T_{1,h_1}$ containing 
that point, retrieves the corresponding interface DoFs, and evaluates the shape functions $\mu_j^{(1)}$ at the destination 
coordinates. The main steps are reported in Algorithm~\ref{algo:setupL}. In parallel, the destination points are communicated 
across processes so that each processor can identify the locally relevant source contributions. This increases memory usage only 
marginally, while simplifying the construction of the interpolation operator and reducing communication during its application.

For geometrically non-conforming interfaces, transfer operators are built by rescaled localized radial basis function (RL-RBF) 
interpolation. In this case, no direct correspondence exists between source and destination interface DoFs, either geometrically 
or in their parallel distribution across MPI processes. Therefore, for each destination point (for instance, on the interface 
$\Gamma_2$), one must identify the subset of source interface DoFs on $\Gamma_1$ lying within the prescribed support radius 
$r$ involved in the definition of (\ref{eq:Wendland}). To accelerate this step, the source support points on $\Gamma_1$
are stored in an R-tree data structure \cite{guttman1984rtrees,leutenegger1997str}, which enables efficient proximity queries and 
allows one to construct localized interpolation stencils without resorting to global point-to-point comparisons. The main steps 
are summarized in Algorithm~\ref{algo:setupRBF}.

Compared with the Lagrange case, the RL-RBF setup involves an additional geometric-search stage, which is required to identify 
the source support points contributing to each destination point. For small radii, this search is the main cost in the construction of the
RL-RBF operators, while for large radii the factorization of $\Phi_{kk}$ described below dominates. Since these operations are restricted to the interface, they may also affect scalability when the interpolation work becomes
non-negligible with respect to the subdomain solves.

From the parallel point of view, interpolation-related operations are intrinsically less scalable than the subdomain solves, 
since they are performed only on the lower-dimensional interface rather than on the whole volume mesh. In particular, during 
assembly and matrix-vector application, only the processes owning destination interface cells are active (the factorization of $\Phi_{kk}$ is the exception, as it is distributed over all processes). Nevertheless,
the number of interface degrees of freedom is much smaller than the number of volume unknowns, so the overall performance 
is still mainly determined by the cost of the subdomain solves. Alternative interface partitioning strategies may improve
the scalability of interpolation-related operations. For instance, load-balanced approaches in which all processes are assigned 
a portion of the interface have been shown to improve the scalability of MORTAR-based projection kernels 
\cite{Mayr2023,mayr2021dynamic}. In the present setting, however, the current strategy provides a satisfactory compromise, 
since the dominant cost of the solution phase remains associated with solving the subdomain problems.

\begin{algorithm}[t]
\caption{Setup of Lagrange Interpolation Stencils}
\label{algo:setupL}
\begin{algorithmic}[1]
\State \textbf{Input:} List of destination points $\mathcal{P}$
\State \textbf{Output:} Local interpolation stencil map
\For{cells $K$ in mesh $\mathcal{T}_h$}
\For{points $p_i \in \mathcal{P}$ not yet matched}
\If{$p_i \in K$}
\State Map $p_i$ to reference coordinates $\hat{p}_i$
\State Get local DoF indices on $K$
\For{DoFs $j$ on $K$}
\If{DoF $j$ is on the interface}
\State Evaluate shape function $\mu_j(\hat{p}_i)$
\State Add $(j, \mu_j(\hat{p}_i))$ to the map entry for $p_i$
\EndIf
\EndFor
\EndIf
\EndFor
\EndFor
\State Perform MPI communication to merge destination point data
\end{algorithmic}
\end{algorithm}

\begin{algorithm}[t]
\caption{Setup of RL-RBF Interpolation Stencils}
\label{algo:setupRBF}
\begin{algorithmic}[1]
\State \textbf{Input:} List of destination points $\mathcal{P}$, list of source support points $\mathcal{S}$, support radius $r$
\State \textbf{Output:} Local interpolation stencil map
\State Build an R-tree on the source support points $\mathcal{S}$
\For{each destination point $p_i \in \mathcal{P}$}
    \State Query the R-tree to identify all source points $s_j \in \mathcal{S}$ such that $\|p_i - s_j\| < r$
    \If{no source points are found}
        \State \textbf{continue}
    \EndIf
    \State Assemble the local RL-RBF stencil associated with $p_i$
    \State Store the corresponding stencil coefficients in the interpolation map
\EndFor
\State Perform MPI communication to distribute the stencil data according to interface ownership
\end{algorithmic}
\end{algorithm}

Unlike the Lagrange case, each application of the RL-RBF operators \eqref{eq:interg} 
requires one solve with the matrix $\Phi_{kk}$, i.e. two solves per GMRES iteration.
For small support radii, $\Phi_{kk}$ is sparse, and we use the conjugate gradient method. 
For large radii, $\Phi_{kk}$ becomes dense and ill-conditioned, and CG needs thousands of 
iterations per solve. Since $\Phi_{kk}$ does not change during the simulation, in this case we compute once, 
in parallel, its Cholesky factorization and its inverse with \texttt{ScaLAPACK}~\cite{scalapack}, so that every subsequent 
solve is a distributed dense matrix-vector product; we switch to this strategy when at least $1\%$ of the 
entries of $\Phi_{kk}$ are nonzero.
\label{sec:phi_solve}

\subsection{Solution phase}

Once the local and interface operators have been assembled, the coupled problem is solved through a matrix-free Schur complement strategy. This phase includes the evaluation of the Schur operator, the iterative solution of the interface problem, and the application of the corresponding preconditioner.

\subsubsection{Schur complement algorithm}
\label{sec:SchurEq}

The matrix-free preconditioned GMRES method requires the evaluation of the action of the Schur complement operator $S$ on an array defined on the master interface $\overline \Gamma_1$.

First, by linearity of the differential operator $L$, the global solution $\mathbf{u}_k$ on each subdomain $\Omega_k$ can be decomposed as
\[
\mathbf{u}_k = \mathbf{u}_k^{(f)} + \mathbf{u}_k^{(\lambda)},
\]
where $\mathbf{u}_k^{(f)}$ accounts for internal forcing and boundary data, while $\mathbf{u}_k^{(\lambda)}$ represents the contribution of the unknown interface trace $\boldsymbol\lambda$. The first component is computed, for $k=1,2$, by solving
\begin{equation}\label{eq:localsystem_f}
\begin{cases}
A_{k,k}\mathbf{u}_k^{(f)} = \mathbf{f}_k - A_{k,\overline \Gamma_k}\mathbf{u}_{\overline\Gamma_k}^{(f)},\\
\mathbf{u}_{\overline\Gamma_k}^{(f)} = 0,
\end{cases}
\end{equation}
while the second one is obtained, for $k=1,2$, by solving
\begin{equation}\label{eq:localsystem_lambda}
\begin{cases}
A_{k,k}\mathbf{u}_k^{(\lambda)} = \mathbf{0}_k - A_{k,\overline \Gamma_k}\boldsymbol\lambda_k,\\
\boldsymbol\lambda_k =
\begin{cases}
\boldsymbol\lambda & \text{if } k=1,\\
Q_{21}\boldsymbol\lambda & \text{if } k=2.
\end{cases}
\end{cases}
\end{equation}
The corresponding matrix-vector product is described in Algorithm~\ref{algo:schur-mvp}.

The complete solution procedure for \eqref{eq:schur} comprises four steps:
\begin{description}
    \item[\emph{Step 1.}] Compute $\mathbf{u}_k^{(f)}$ on each subdomain ($k=1,2$) by imposing homogeneous Dirichlet data at the interface, that is, by solving \eqref{eq:localsystem_f}. If non-homogeneous Dirichlet data $g_D$ are prescribed on $\partial\Omega_D$, then $u_k^{(f)}=g_D$ must be imposed on $\partial\Omega_{D,k}$ (see, e.g., \cite[Sect 2.4]{gervasio2019}).
    \item[\emph{Step 2.}] Compute the local residual on each interface,
    \[
    \boldsymbol\chi_k=\mathbf f_{\overline\Gamma_k}-A_{\overline \Gamma_k,k}\mathbf u_k^{(f)},
    \]
    and then the right-hand side
    \[
    \boldsymbol\chi=\boldsymbol\chi_1+Q_{12}\boldsymbol\chi_2
    \]
    of \eqref{eq:schur}. The vector $\boldsymbol\chi$ expresses the balance of fluxes across the interface.
    \item[\emph{Step 3.}] Solve the Schur complement system \eqref{eq:schur} using an iterative matrix-free method, with the matrix-vector product described in Algorithm~\ref{algo:schur-mvp}.
    \item[\emph{Step 4.}] Compute $\mathbf{u}_k^{(\lambda)}$ on each subdomain ($k=1,2$) with homogeneous forcing terms, including homogeneous Dirichlet and Neumann data on the external boundary $\partial\Omega_k$, and Dirichlet data $\boldsymbol\lambda_k$ at the interface, that is, by solving \eqref{eq:localsystem_lambda}.
\end{description}

The final solution is obtained by summing the two contributions,
\(
\mathbf{u}_k = \mathbf{u}_k^{(f)} + \mathbf{u}_k^{(\lambda)},
\)
and by setting the master interface values $\mathbf{u}_{\Gamma_1} = \boldsymbol\lambda$.
In our numerical experiments (Section 4), we observed Step 3 to be the most expensive part of the solution phase, and its cost to be dominated by the solution of the two subdomain linear systems. Therefore, the overall efficiency is mainly determined by the performance of the subdomain solvers.

\begin{algorithm}[t]
\caption{Matrix-Vector Product for the Schur Complement System}
\label{algo:schur-mvp}
\begin{algorithmic}[1]
\State \textbf{Input:} Interface vector $\mathbf{p}_{\overline{\Gamma}_1}$
\State \textbf{Output:} $\mathbf v=S\mathbf{p}_{\overline{\Gamma}_1}$
\State Compute $\mathbf{p}_{\overline{\Gamma}_2} = Q_{21}\mathbf{p}_{\overline{\Gamma}_1}$
\For{$k = 1,2$}
    \State Solve $A_{k,k}\mathbf{u}_k = -A_{k,\overline\Gamma_k}\mathbf{p}_{\overline\Gamma_k}$
    \State Compute $\mathbf{r}_{\overline{\Gamma}_k} = A_{\overline{\Gamma}_k,k}\mathbf{u}_k + A_{\overline{\Gamma}_k,\overline{\Gamma}_k}\mathbf{p}_{\overline{\Gamma}_k}$
\EndFor
\State Compute $\mathbf{v} = \mathbf{r}_{\overline{\Gamma}_1} + Q_{12}\mathbf{r}_{\overline{\Gamma}_2}$
\State \Return $\mathbf{v}$
\end{algorithmic}
\end{algorithm}

\subsubsection{Optimal preconditioner}

The convergence of the interface problem $S \boldsymbol\lambda = \boldsymbol\chi$ depends on the spectral properties of the Schur complement operator $S$, which is in general dense and ill-conditioned. To obtain robust convergence with respect to the discretization parameters $h_k$ and $p_k$, we introduce a preconditioner based on the solution of an auxiliary Neumann-to-Dirichlet problem on the master subdomain $\Omega_1$, in the spirit of the Steklov--Poincar\'e formulation of the Dirichlet--Neumann method \cite{Marini1989}. The action of the preconditioner $P$ is defined in matrix-free form through the solution of a differential problem involving the same bilinear form used in the master subproblem.

Let $\mathbf{r}$ be a vector with the same dimension as the degrees of freedom on the interface $\overline \Gamma_1$. Applying the preconditioner $P$ to $\mathbf{r}$ corresponds to computing $\mathbf{z}=P^{-1}\mathbf{r}$ through the following steps:
\begin{enumerate}
    \item Interpret $\mathbf{r}$ as the array of DoFs of a finite element function $r$ defined on $\overline \Gamma_1$ and representing a Neumann boundary datum.
    \item Solve the following differential problem on $\Omega_1$:
    \begin{equation}\label{eq:precond}
    \begin{cases}
    L v = 0 & \text{in } \Omega_1, \\
    \partial_L v = r & \text{on } \overline\Gamma_1, \\
    v = 0 & \text{on } \partial \Omega_{1,D} \setminus \overline\Gamma_1, \\
    \partial_L v = 0 & \text{on } \partial \Omega_{1,N} \setminus \overline\Gamma_1,
    \end{cases}
    \end{equation}
    using the same bilinear form and finite element discretization adopted for the primal problem in the master subdomain.
    \item Extract the trace of the resulting solution on $\overline\Gamma_1$, namely $z=v|_{\overline\Gamma_1}$, and define the vector $\mathbf{z}$ collecting the DoFs of $z$.
\end{enumerate}

In the conforming case, this construction yields a preconditioner that is spectrally equivalent to the Schur complement operator $S$, so that the eigenvalues of the preconditioned system $P^{-1}S$ remain bounded independently of the mesh size and the local polynomial degree \cite{QuarteroniValli1999}. Consequently, the number of Krylov iterations remains stable under mesh refinement. The same behavior is also observed numerically in the non-conforming case. The auxiliary problem \eqref{eq:precond} is solved with the same finite element discretization as the master problem and is preconditioned by algebraic multigrid. The action of the preconditioner is reported in Algorithm~\ref{algo:schur-preconditioner}, while the overall \textsc{Internodes} solution procedure is summarized in Algorithm~\ref{algo:Schur}.

All local subdomain systems, including \eqref{eq:localsystem_f}, \eqref{eq:localsystem_lambda}, and the auxiliary problem \eqref{eq:precond}, are solved using the preconditioned conjugate gradient (CG) method with an algebraic multigrid preconditioner.

\begin{algorithm}[t]
\caption{Action of the Schur Preconditioner $P$}
\label{algo:schur-preconditioner}
\begin{algorithmic}[1]
\State \textbf{Input:} Interface residual vector $\mathbf{r}$ on $\Gamma_1$
\State \textbf{Output:} Preconditioned vector $\mathbf{z}=P^{-1}\mathbf{r}$
\State Interpret $\mathbf{r}$ as a Neumann boundary condition on $\overline\Gamma_1$
\State Set all volume and boundary source terms to zero
\State Solve the variational formulation of problem \eqref{eq:precond} using the same bilinear form as in the master problem
\State Extract the trace of the solution on the interface, $z=v|_{\overline\Gamma_1}$, and define $\mathbf z$ as the array containing the DoFs of $z$
\State \Return $\mathbf{z}$
\end{algorithmic}
\end{algorithm}

\begin{algorithm}[t]
\caption{INTERNODES Algorithm}
\label{algo:Schur}
\begin{algorithmic}[1]
\State Build local stiffness, mass, and interpolation matrices. Set up local preconditioners.
\State Initialize the interface vector $\boldsymbol{\lambda}_1^0$ and compute $\boldsymbol{\lambda}_2^0 = Q_{21}\boldsymbol{\lambda}_1^0$.
\For{$k = 1,2$}
    \State Solve $A_{k,k}\mathbf{u}_k^{(f)} = \mathbf{f}_k - A_{k,\overline \Gamma_k}\boldsymbol{\lambda}_k^0$
\EndFor
\For{$k = 1,2$}
    \State Compute $\boldsymbol\chi_{\overline\Gamma_k} = \mathbf{f}_{\overline\Gamma_k} - A_{\overline\Gamma_k,k}\mathbf{u}_k^{(f)} - A_{\overline\Gamma_k,\overline\Gamma_k}\boldsymbol{\lambda}_k^0$
\EndFor
\State Compute $\boldsymbol{\chi} = \boldsymbol\chi_{\overline\Gamma_1} + Q_{12}\boldsymbol\chi_{\overline\Gamma_2}$.
\State Set all problem data to zero and reassemble matrices $A_{k,k}$ and right-hand sides $\mathbf{f}_k$.
\State Solve $S\boldsymbol{\lambda}_1 = \boldsymbol{\chi}$ using preconditioned GMRES, with matrix-vector product from Algorithm~\ref{algo:schur-mvp} and preconditioner $P$ defined in Algorithm~\ref{algo:schur-preconditioner}.
\State Compute $\boldsymbol{\lambda}_2 = Q_{21}\boldsymbol{\lambda}_1$.
\For{$k = 1,2$}
    \State Solve $A_{k,k}\mathbf{u}_k^{(\lambda)} = \mathbf{0}_k - A_{k,\overline\Gamma_k}\boldsymbol{\lambda}_k$
    \State Compute the final solution $\mathbf{u}_k = \mathbf{u}_k^{(f)} + \mathbf{u}_k^{(\lambda)}$
\EndFor
\end{algorithmic}
\end{algorithm}
%%%%%%%%%%%%%%%%%%%%%%%%%%%%%%%%%%%%%%%%%%%%%%%%%%%%%%%%%%%%%%%%%%%%%%%%%%%%%%%%%

%%%%%%%%%%%%%%%%%%%%%%%%%%%%%%%%%%%%%%%%%%%%%%%%%%%%%%%%%%%%%%%%%%%%%%%%%%%%%%%%%
\section{Numerical Results}

In this section, we assess the accuracy and parallel scalability of the \textsc{Internodes} algorithm. The first part (Section~\ref{sec:accuracy}) concerns accuracy tests, where we systematically study convergence properties and quantify errors introduced by employing Lagrange and RL-RBF interpolations in different mesh settings, including structured and hybrid tetrahedral-hexahedral configurations. Additional details for computational costs of the methodology are included. The second part (Section~\ref{sec:scalability}) addresses parallel scalability, where we analyze the efficiency of the solution strategy in distributed-memory environments.

\subsection{Accuracy}
\label{sec:accuracy}

As a model problem, we consider the elliptic operator
\begin{equation}
    L u = -\Delta u + u
\end{equation}
on the domain $\Omega = (-2,2)\times(-1,1)\times(-1,1)$, with data chosen such that the exact solution is
\begin{equation}
    u_{ex}(x,y,z) = e^{x+y+z}.
\end{equation}
Dirichlet boundary conditions are imposed on the planes 
$\{-2,2\}\times(-1,1)\times(-1,1)$, 
while Neumann conditions are prescribed on the complementary part of the boundary, 
$\partial\Omega_N = \partial\Omega \setminus \partial\Omega_D$.

The domain is partitioned into two subdomains,
\begin{equation}
    \Omega_1 = (-2,0)\times(-1,1)\times(-1,1), 
    \qquad
    \Omega_2 = (0,2)\times(-1,1)\times(-1,1),
\end{equation}
and the numerical approximation is denoted as
\begin{equation}
u_h =
\begin{cases}
    u^{(1)}_{h_1}, & \text{in } \Omega_1,\\
    u^{(2)}_{h_2}, & \text{in } \Omega_2,
\end{cases}
\end{equation}
where $u^{(k)}_{h_k}$ is the discrete solution on a mesh of size $h_k$ in $\Omega_k$.  For all the following cases, we set $\Omega_1$ to be the master domain.

\begin{figure}[t!]
    \centering
    \begin{subfigure}{0.48\linewidth}
        \centering
        \includegraphics[width=\linewidth]{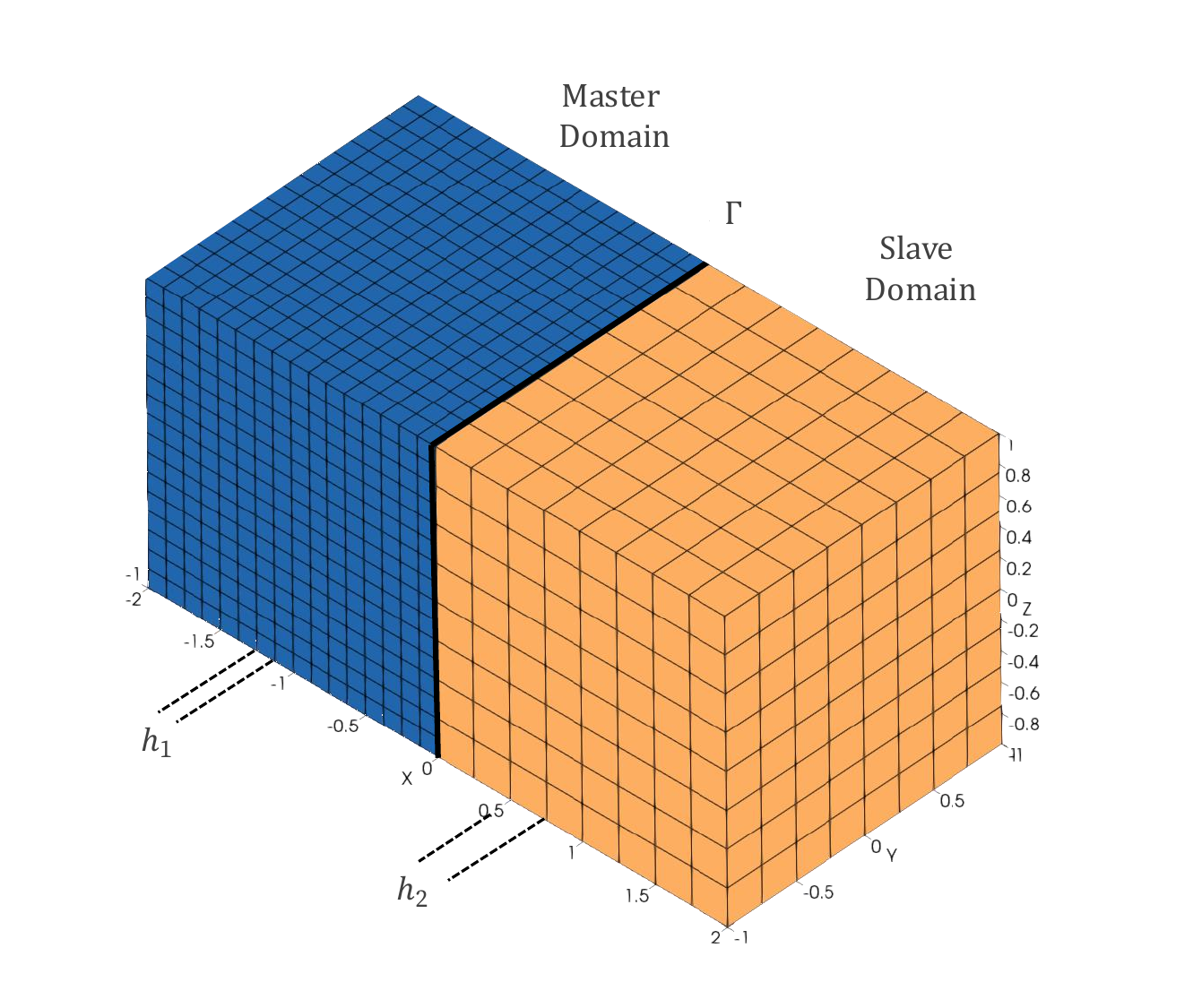}
        \caption{\textit{Geometry-A}: two structured hexahedral subdomains.}
        \label{fig:geometryA-hexa}
    \end{subfigure}\hfill
    \begin{subfigure}{0.48\linewidth}
        \centering
        \includegraphics[width=\linewidth]{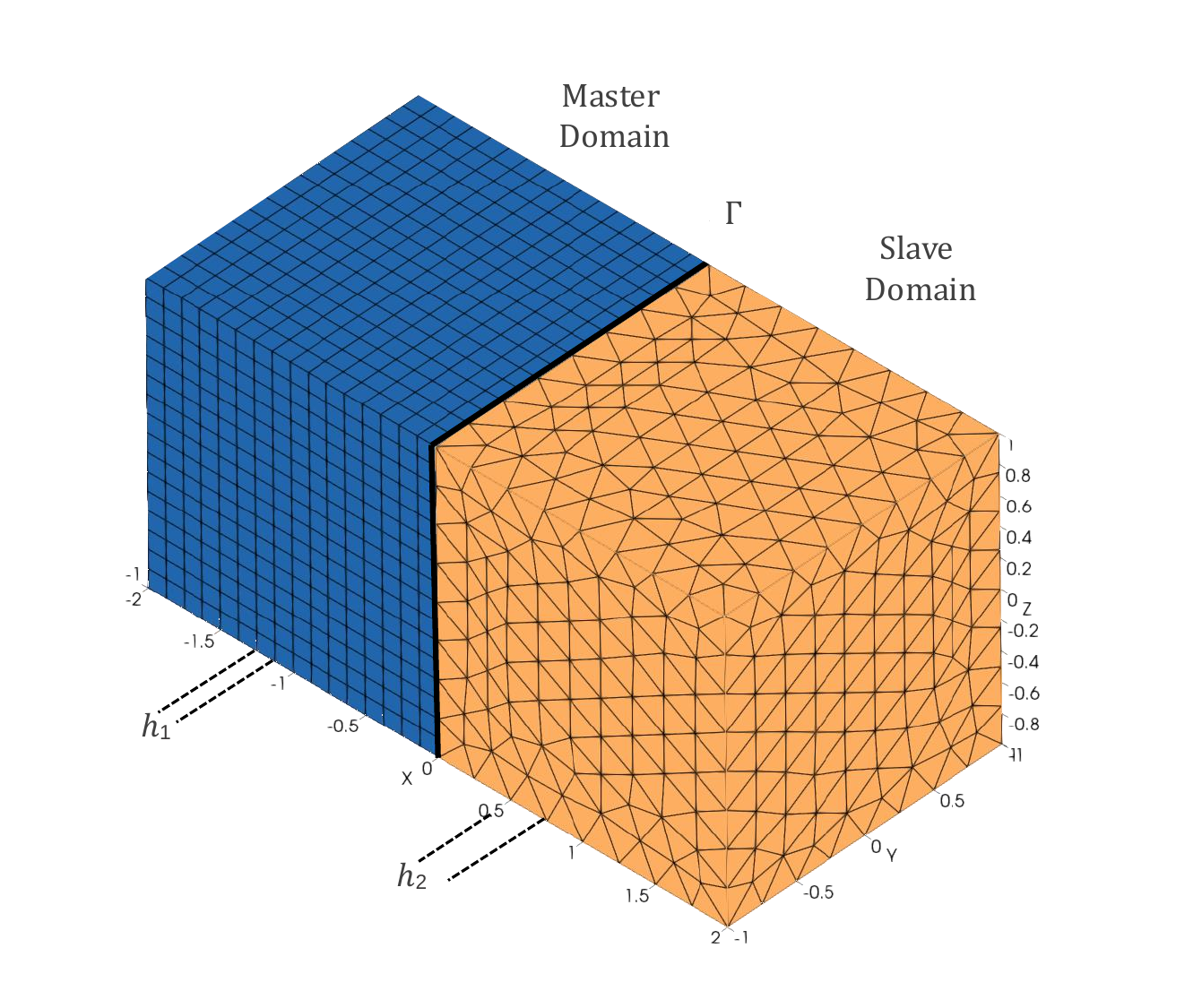}
        \caption{\textit{Geometry-A}: structured hexahedral master domain coupled to an unstructured tetrahedral slave domain.}
        \label{fig:geometryA-tetra}
    \end{subfigure}

    \vspace{0.6em}

    \begin{subfigure}{0.55\linewidth}
        \centering
        \includegraphics[width=\linewidth]{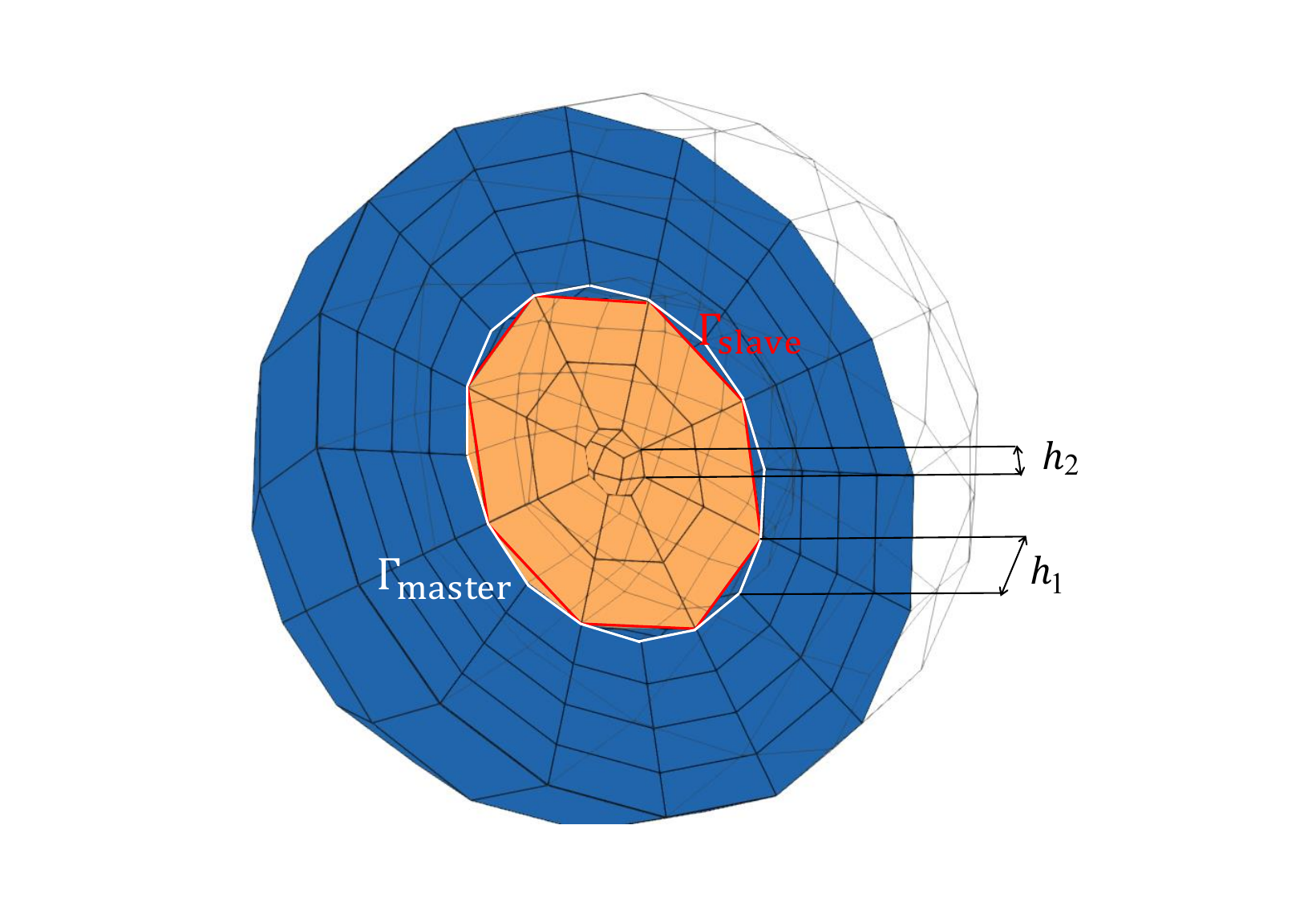}
        \caption{\textit{Geometry-B}: hyper-shell configuration with curved non-matching interface.}
        \label{fig:geometryB-tetra}
    \end{subfigure}
    \caption{Computational geometries used in the numerical tests.}
    \label{fig:geometryA}
\end{figure}

The error is quantified by the broken $H^1$-norm:
\begin{equation}
    e_h = \left(\sum_{k=1}^2 \| u_{ex} - u_{h_k}^{(k)} \|_{H^1(\Omega_k)}^2\right)^{1/2}. 
\end{equation}
Under the standard assumptions ensuring well-posedness \cite{Gervasio2018}, in the case of flat interfaces with Lagrange interpolation, if there exist two positive constants $c_1$ and $c_2$ such that $c_1 \leq h_1/h_2 \leq c_2$ as $h_1, h_2\to 0$, then there exists $C>0$  depending on the solution $u$ but independent of $h_1,h_2$ such that
\begin{equation}\label{eq:optimal_rate}
    e_h \leq C h^p, 
    \qquad h = \max(h_1,h_2), \quad p = \min(p_1,p_2),
\end{equation}
where $p_k$ denotes the polynomial degree of the finite element space in $\Omega_k$.

Furthermore, in our test cases, we observed that \textsc{Internodes} achieves the same optimal rate when supported by RL-RBF interpolation, provided the interpolation operators are sufficiently accurate relative to the discretization spaces, which requires an appropriate tuning of the kernel radius $r$ \cite{Gervasio2018}.

\subsubsection{Comparison with Single Domain Solver}

We first assess the consistency of the proposed algorithm by comparing the discrete solution $u_h$ against a reference single-domain solution $u_{\mathrm{h,mon}}$ computed on a uniformly refined conforming mesh. The computational domain, hereafter referred to as \textit{Geometry-A}, consists of two structured hexahedral subdomains sharing a conforming interface $\Gamma$ (Fig.~\ref{fig:geometryA}). Since the interface is conforming, the Lagrange interpolation operator reduces to the identity, ensuring that the comparison is not affected by interpolation artifacts.  

\begin{figure}[t]
\centering
\begin{subfigure}{0.48\textwidth}
    \centering
    \includegraphics[width=\linewidth]{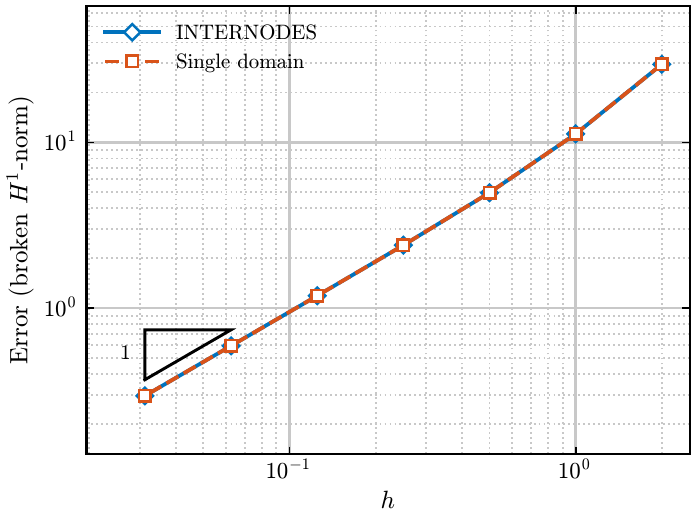}
    \caption{$p=1$ elements}
\end{subfigure}
\begin{subfigure}{0.48\textwidth}
    \centering
    \includegraphics[width=\linewidth]{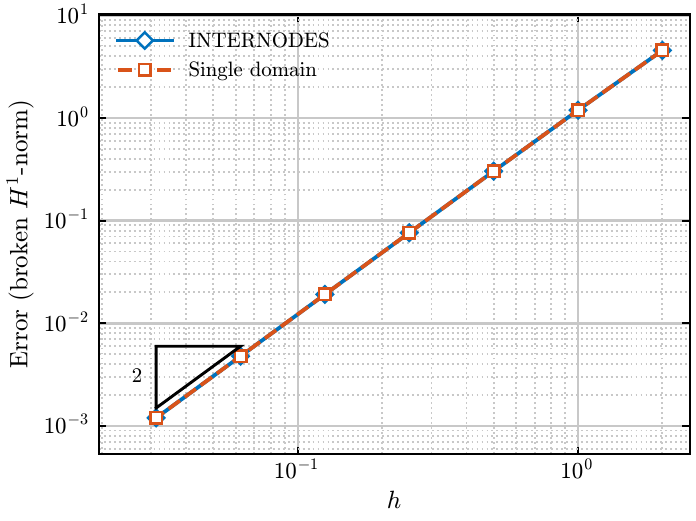}
    \caption{$p=2$ elements}
\end{subfigure}

    \caption{Convergence of the broken $H^1$-norm error for \textit{Geometry-A}, consisting of two conforming hexahedral subdomains. The results show that \textsc{Internodes} reproduces the optimal convergence rates of the finite element discretization and matches the accuracy of the single-domain solver.}
    \label{fig:convergence_lagrange}
\end{figure}

The error is quantified in the broken $H^1$-norm w.r.t. the exact solution and evaluated across successive mesh refinements. 
Figure~\ref{fig:convergence_lagrange} reports the convergence obtained by prescribing $p_1=p_2=1$ and $p_1=p_2=2$.
The results confirm that the \textsc{Internodes} formulation reproduces the optimal convergence rates of the underlying finite element discretization. In addition, the method attains accuracy comparable to that of the single-domain solver when both are applicable.  

These observations show that, under conforming conditions, \textsc{Internodes} preserves the theoretical convergence properties and does not introduce additional error with respect to the single-domain baseline.

\subsubsection{Interpolation on Structured Meshes: effect of RBF radius}\label{sec:refsec}

We next analyze interpolation on structured hexahedral meshes using both Lagrange interpolation and RBFs. 
For each case, we measure the broken $H^1$-norm error as a function of mesh refinement.
As in the previous case, we use \textit{Geometry-A} (Figure \ref{fig:geometryA}), but we now introduce non-conforming meshes.
In particular, we set $h_2 = 2h_1$ and vary the mesh size accordingly. 
For the RBF radius \(r\), we set \(r = r_f\, h_k\), where $h_k$ is the average cell diameter in the subdomain $\Omega_k$ from which we interpolate, and vary the scaling factor \(r_f\). For the sake of simplicity in generating meshes with \dealII{.II} by the refinement process, the slave mesh size is twice the master one. However, the formulation of \ac{IN}, as well as its performance and accuracy, are independent of this particular setting \cite{Deparis2016,Gervasio2018}.

\begin{figure}[t]
\centering
\begin{subfigure}{0.48\textwidth}
    \centering
    \includegraphics[width=\linewidth]{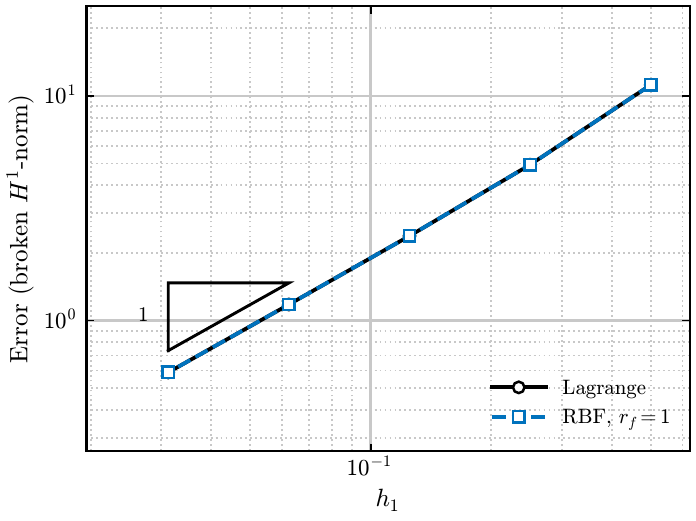}
    \caption{\(\,p_1=p_2=1\): Lagrange vs.\ RL-RBF on \textit{Geometry-A} with \(h_{\textrm{ slave}}=h_2=2h_1\).}
\end{subfigure}\hfill
\begin{subfigure}{0.48\textwidth}
    \centering
    \includegraphics[width=\linewidth]{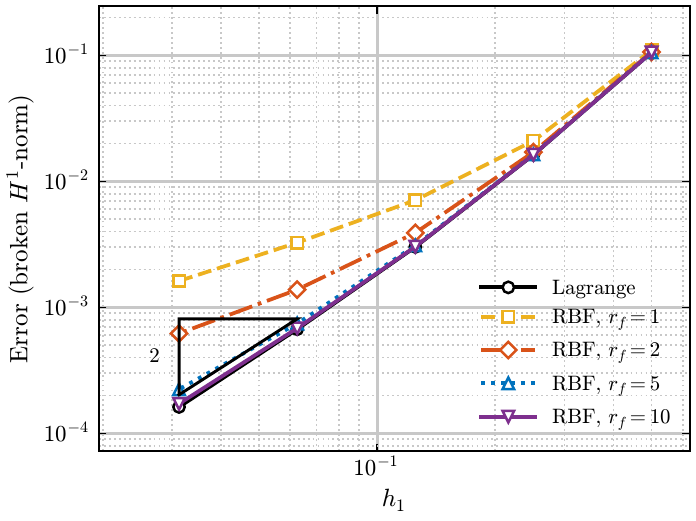}
    \caption{\(\,p_1=2,\; p_2=3\): Lagrange vs.\ RL-RBF on \textit{Geometry-A} with \(h_{\textrm{ slave}}=h_2=2h_1\).}
\end{subfigure}
\caption{Broken \(H^1\)-error under mesh refinement for non-matching structured meshes on \textit{Geometry-A}. In the RL-RBF case, the support radius is set to \(r=r_f h_k\) (varying \(r_f\)).}
\label{fig:interpolation_structured}
\end{figure}

Figure~\ref{fig:interpolation_structured} reports representative convergence trends for an equal-order case ($p_1=p_2=1$) and for a mixed-order configuration ($p_1=2, p_2=3$).
In the Lagrange case, the results exhibit the expected algebraic rates, with the overall convergence dictated by the minimum polynomial degree across the subdomains, in agreement with~\eqref{eq:optimal_rate}. For RBF interpolation, the convergence is sensitive to the radius: too small radii lead to loss of accuracy, while larger radii restore the optimal rate.  

Overall, the interpolation results on structured meshes are consistent with theoretical expectations and indicate that, once the radius is properly tuned, the RL-RBF operators support optimal convergence within \textsc{Internodes}.

In addition to the error behaviour, it is important to quantify the cost induced by increasing the RBF support radius. Figure~\ref{fig:gmres_it}(a) reports the wall-clock time, measured on CINECA's Galileo100 (G100) cluster (see Section~\ref{sec:scalability} for hardware details), of the RL-RBF interpolation (assembly of the interpolation operators and all interpolations and normal-derivative evaluations) on the finest mesh as a function of $r_f$, for three ways of solving the systems with $\Phi_{kk}$ in \eqref{eq:interp}: the conjugate gradient method (CG), CG preconditioned by algebraic multigrid (CG + AMG), and a dense Cholesky factorization of $\Phi_{kk}$ computed once in parallel, after which every solve is a dense matrix-vector product. With CG the cost grows by almost four orders of magnitude between $r_f=1$ and $r_f=10$, as $\Phi_{kk}$ becomes denser and worse conditioned, and AMG does not help. The cost of the factorization depends on the size of the interface but hardly on the radius: CG is preferable for $r_f\le 2$, whereas for larger supports the factorization is faster by up to a factor of about 360. All three strategies give the same errors.

\subsubsection{Effect of the preconditioner}

\begin{figure}[t]
\centering
\begin{subfigure}{0.48\textwidth}
    \centering
    \includegraphics[width=\linewidth]{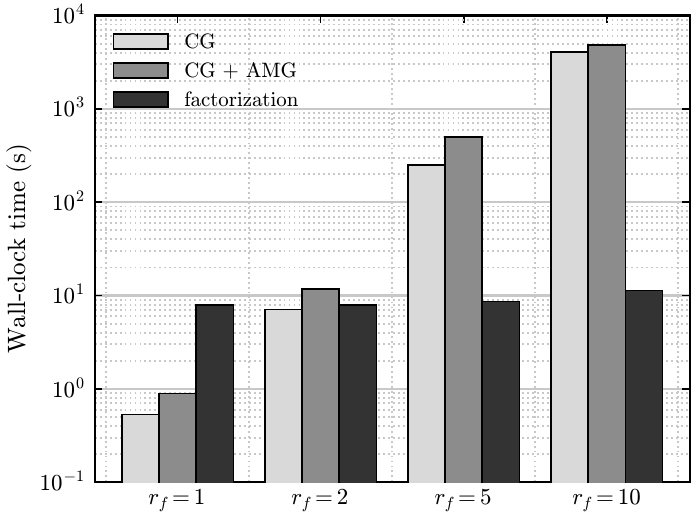}
    \caption{Wall-clock time of the RL-RBF interpolation vs. radius factor}
\end{subfigure}
\begin{subfigure}{0.48\textwidth}
    \centering
    \includegraphics[width=\linewidth]{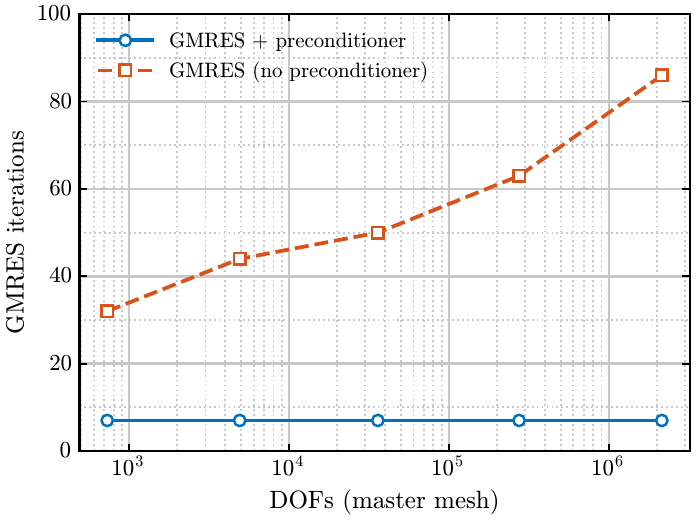}
    \caption{GMRES iterations with and without preconditioning}
\end{subfigure}

    \caption{Computational performance for \textit{Geometry-A}. 
    (a) Wall-clock time of the RL-RBF interpolation (assembly of the interpolation operators and all interpolations and normal-derivative evaluations) on the finest mesh as a function of the radius factor $r_f$, with $\Phi_{kk}$ solved by CG, by CG preconditioned with algebraic multigrid, and by a one-time dense Cholesky factorization.
    (b) Number of GMRES iterations required to solve the interface problem (\ref{eq:schur}), with and without the proposed preconditioner, as a function of the number of degrees of freedom $N_h$ of the master subdomain.}
    \label{fig:gmres_it}
\end{figure}

To assess the effectiveness of the proposed preconditioner, we solve the Schur-complement interface system \eqref{eq:schur} using GMRES, both with and without preconditioning, and record the number of iterations required to reduce the relative residual \(\|\textbf{r}_k\|_2/\|\textbf{r}_0\|_2\) below \(10^{-8}\).
We consider the same progressive mesh configuration and polynomial degrees as in the previous test case ($p_1=2$, $p_2=3$), with the number of degrees of freedom \(N_h\) (master) ranging from \(7.29\times 10^2\) to \(2.15\times 10^6\). The resulting iteration counts are reported in Fig.~\ref{fig:gmres_it}(b).

Without preconditioning, the iteration count increases from \(32\) to \(86\) as \(N_h\) grows in the range specified above, indicating a marked deterioration of the convergence rate under mesh refinement. In contrast, preconditioned GMRES converges in exactly seven iterations for all refinement levels. This mesh-independent behavior suggests that the spectrum of the preconditioned operator remains uniformly bounded with respect to the mesh size, consistent with the notion of an optimal preconditioner.

\subsubsection{Interpolation on non-conforming hybrid tetrahedral-hexahedral meshes}

Finally, we investigate hybrid discretizations coupling tetrahedral and hexahedral elements across a non-conforming interface. This mismatch in mesh elements at the interface can be handled through RL-RBF interpolation. We consider the same domain as in \textit{Geometry-A}, but with different element types in the two subdomains, as illustrated in Fig.~\ref{fig:geometryA-tetra}. Specifically, we prescribe a hexahedral mesh of size \(h_1\) on the master domain and a tetrahedral mesh of characteristic size \(h_2\) on the slave domain. There is no relation between the square and triangular faces on the two interfaces. We also consider the opposite configuration, with tetrahedra in the master domain and hexahedra in the slave one.

\begin{figure}[t]
\centering
\begin{subfigure}{0.48\textwidth}
    \centering
    \includegraphics[width=\linewidth]{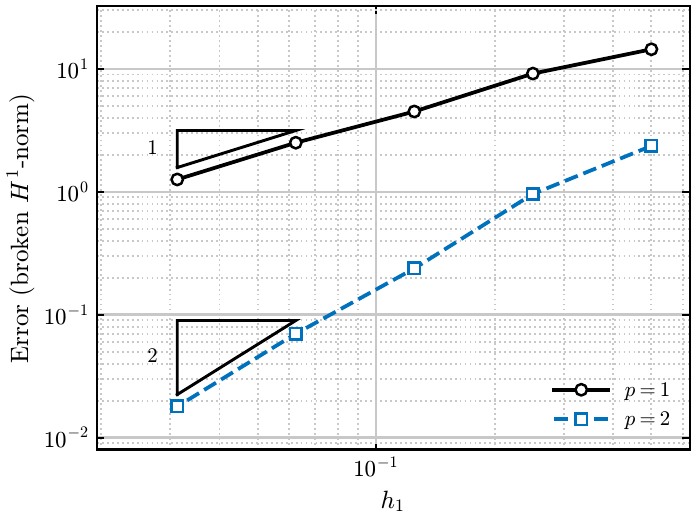}
    \caption{\textit{Geometry-A}: hexahedral master subdomain ($\mathbb Q_p$) coupled to a tetrahedral slave one ($\mathbb P_p$), with \(h_2=2h_1\).}
\end{subfigure}\hfill
\begin{subfigure}{0.48\textwidth}
    \centering
    \includegraphics[width=\linewidth]{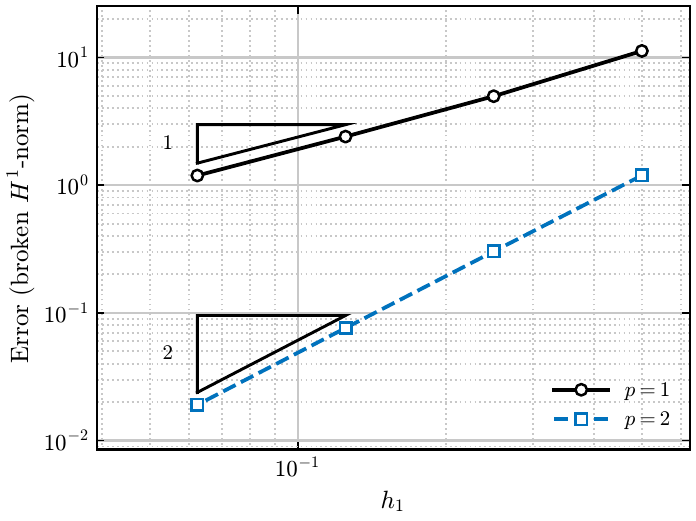}
    \caption{\textit{Geometry-A}: tetrahedral master subdomain ($\mathbb P_p$) coupled to a hexahedral slave one ($\mathbb Q_p$), with \(h_2=2h_1\).}
\end{subfigure}
\caption{Broken \(H^1\)-error under mesh refinement for hybrid tetrahedral-hexahedral couplings using RL-RBF interpolation. The RL-RBF radius factor is \(r_f=1\) for \(p=1\) and \(r_f=5\) for \(p=2\).}
\label{fig:interpolation_unstructured}
\end{figure}

We use $\mathbb Q_p$ elements on the hexahedral mesh and $\mathbb P_p$ elements on the tetrahedral one, with \(p=1\) and \(p=2\). Errors are evaluated in the broken \(H^1\)-norm under mesh refinement, with \(h_2 = 2h_1\). We set the RBF radius factor to \(r_f=1\) for \(p=1\) and to \(r_f=5\) for \(p=2\). The corresponding convergence curves are shown in Fig.~\ref{fig:interpolation_unstructured}. The results confirm that the proposed method attains the expected algebraic convergence rates. Importantly, accuracy is preserved despite the non-matching discretizations at the interface.

% - Geometry partitions (48 MPI tasks) -
\begin{figure}[t]
\centering
\begin{subfigure}{0.48\textwidth}
    \centering
    \includegraphics[width=\linewidth]{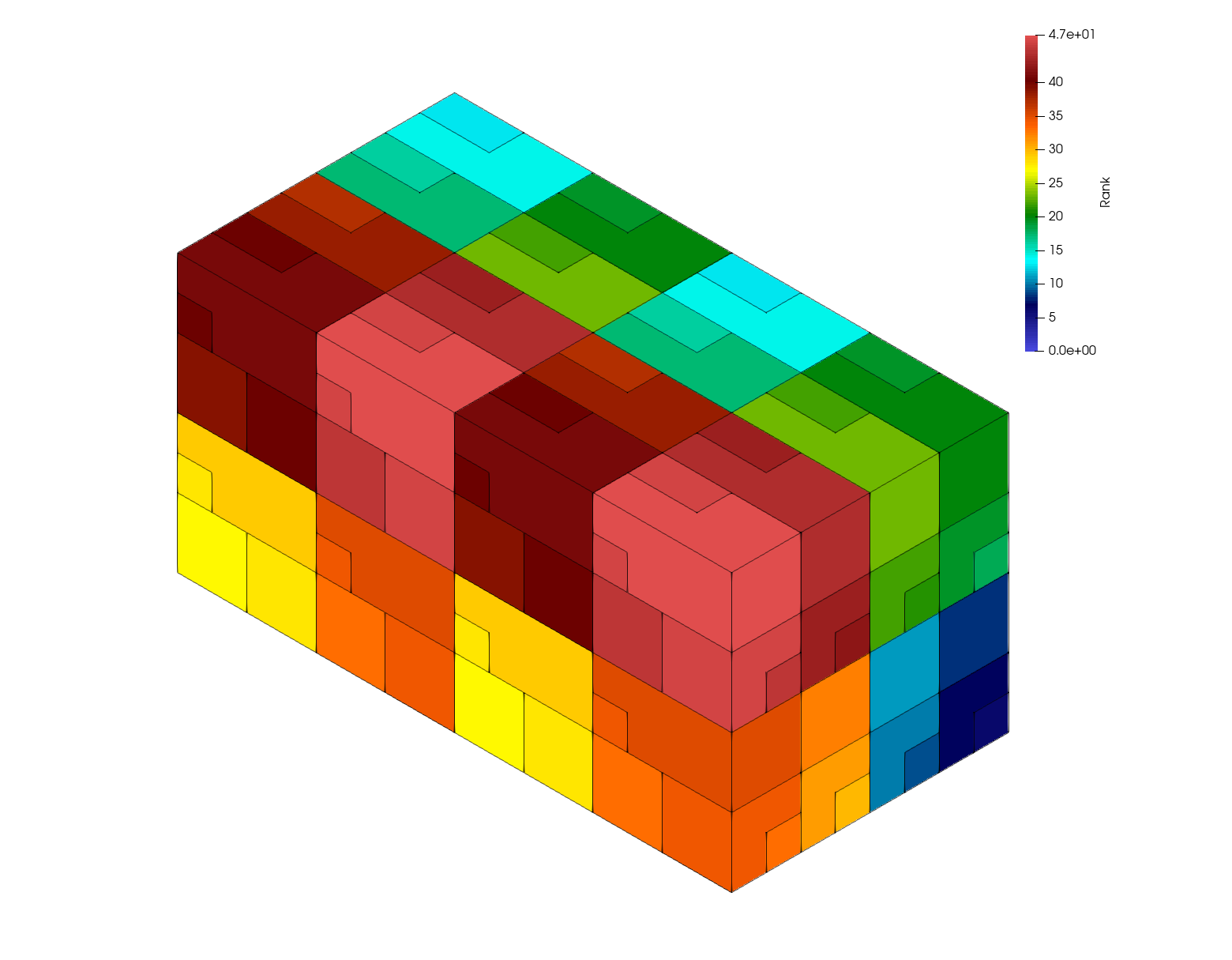}
    \caption{\textit{Geometry-A}: example partitioning for \(N_{p,0}=48\) MPI processes.}
\end{subfigure}\hfill
\begin{subfigure}{0.48\textwidth}
    \centering
    \includegraphics[width=\linewidth]{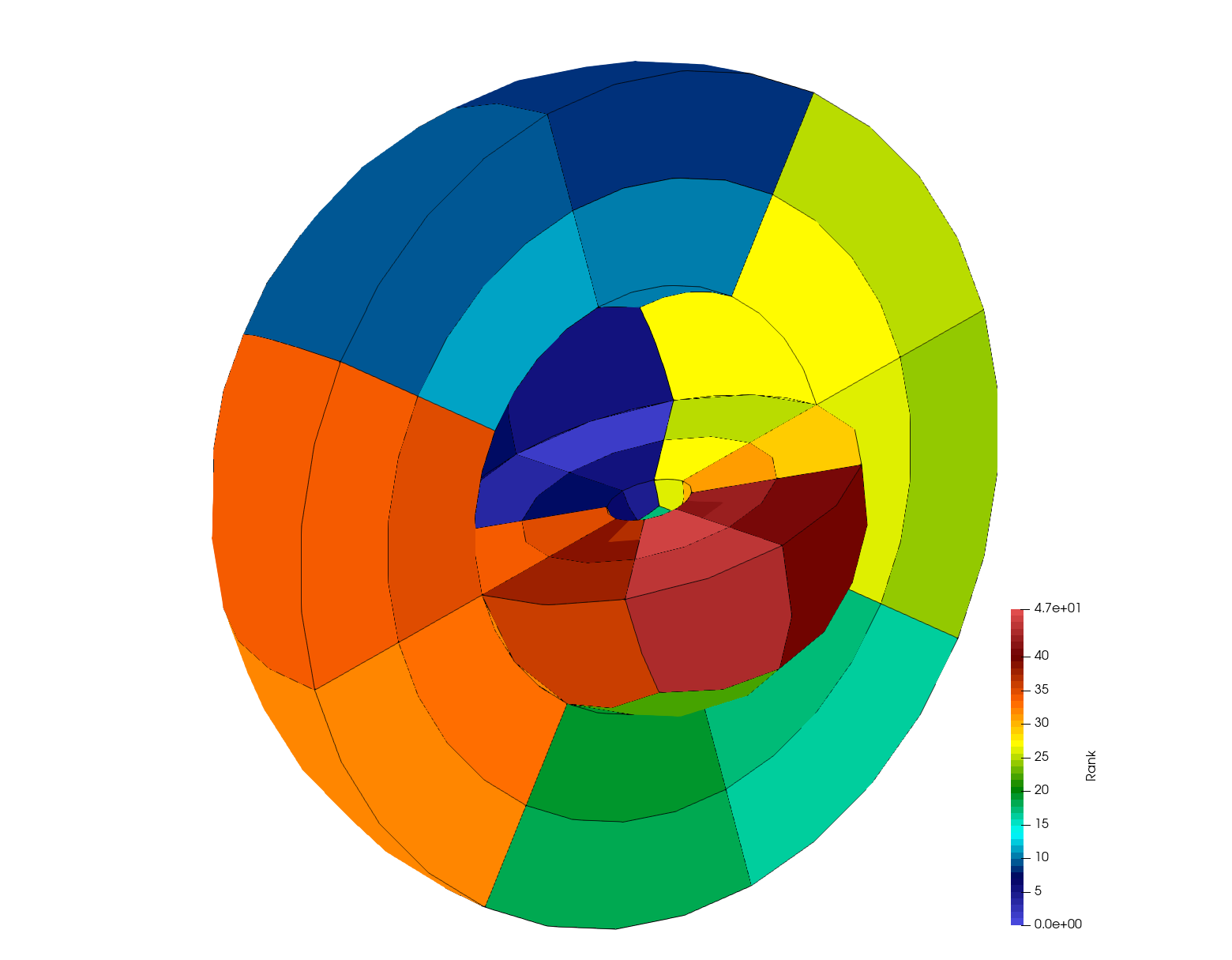}
    \caption{\textit{Geometry-B}: example partitioning for \(N_{p,0}=48\) MPI processes.}
\end{subfigure}
\caption{Representative domain decompositions used in the strong-scaling tests.}
\label{fig:scalab1}
\end{figure}

% - Geometry-A results (Tests 1-3) -
\begin{figure}[htp!]
\centering
\begin{subfigure}{0.48\textwidth}
    \centering
    \includegraphics[width=\linewidth]{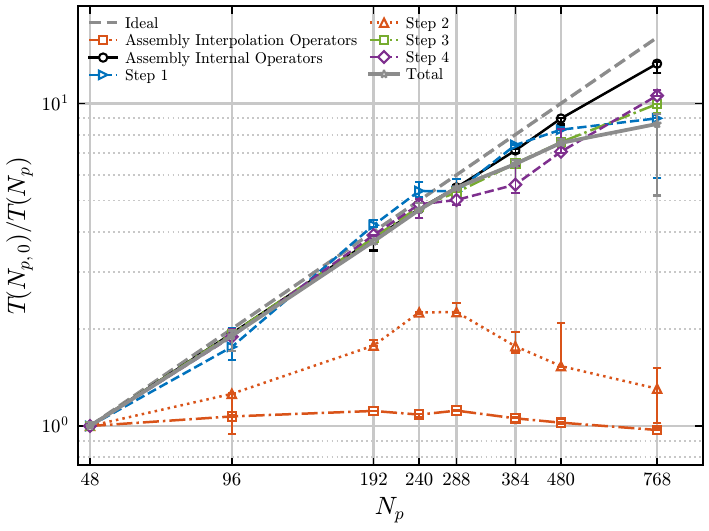}
    \caption{Speedup (Test~1).}
\end{subfigure}\hfill
\begin{subfigure}{0.48\textwidth}
    \centering
    \includegraphics[width=\linewidth]{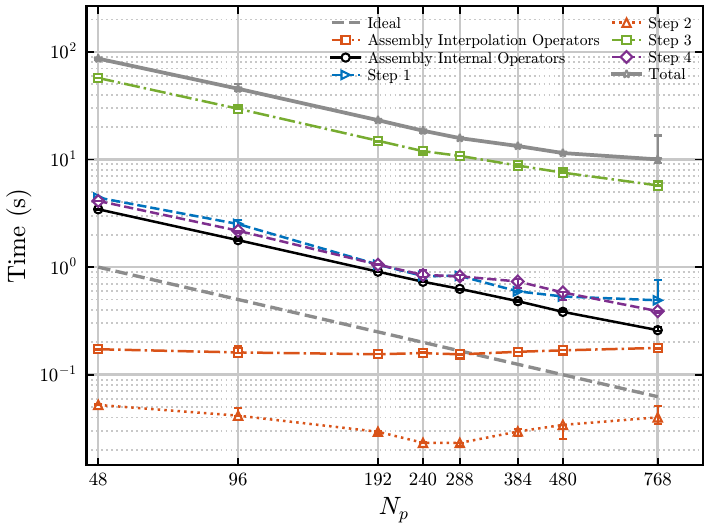}
    \caption{Wall-clock time (Test~1).}
\end{subfigure}

\begin{subfigure}{0.48\textwidth}
    \centering
    \includegraphics[width=\linewidth]{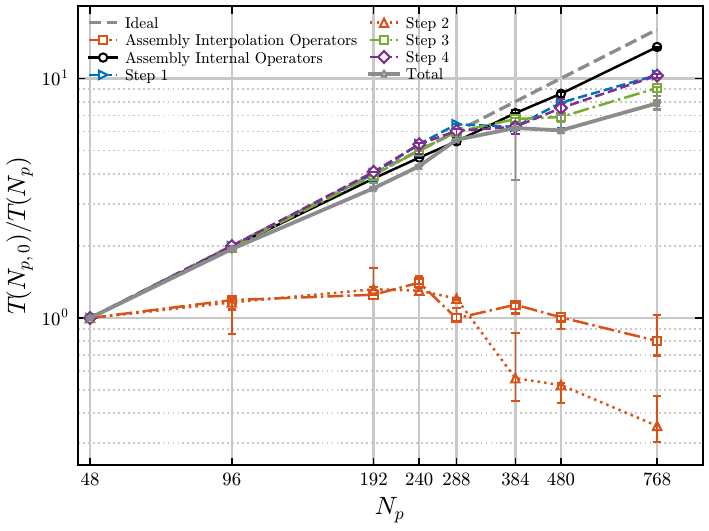}
    \caption{Speedup (Test~2).}
\end{subfigure}\hfill
\begin{subfigure}{0.48\textwidth}
    \centering
    \includegraphics[width=\linewidth]{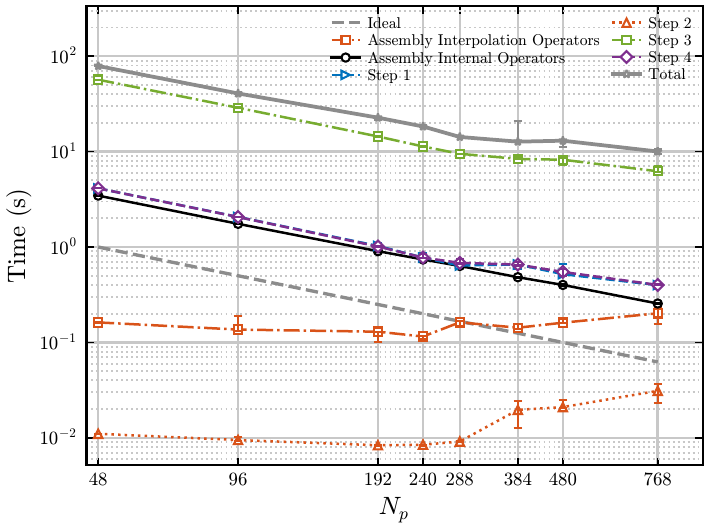}
    \caption{Wall-clock time (Test~2).}
\end{subfigure}

\begin{subfigure}{0.48\textwidth}
    \centering
    \includegraphics[width=\linewidth]{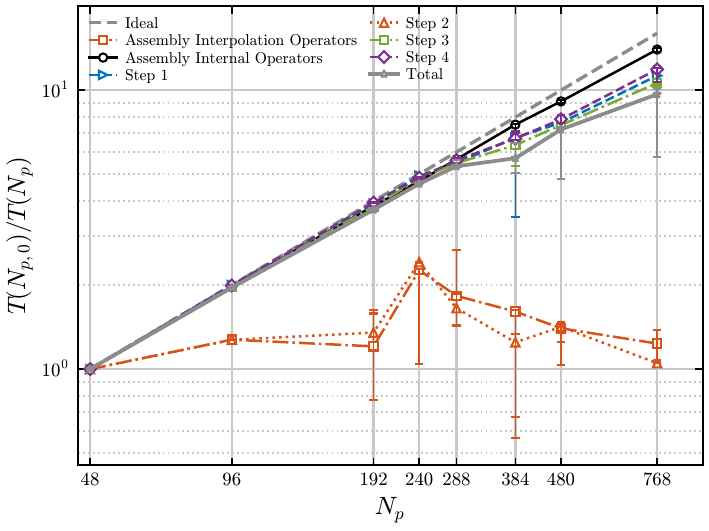}
    \caption{Speedup (Test~3).}
\end{subfigure}\hfill
\begin{subfigure}{0.48\textwidth}
    \centering
    \includegraphics[width=\linewidth]{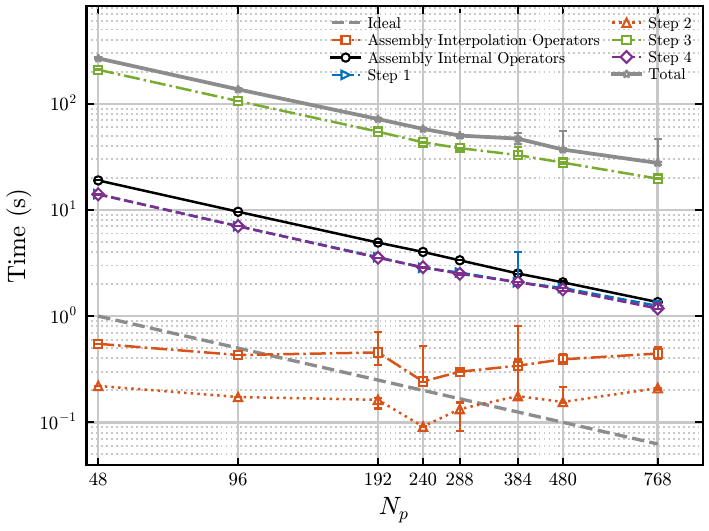}
    \caption{Wall-clock time (Test~3).}
\end{subfigure}
\caption{Strong-scaling results for \textit{Geometry-A}. Panels (a,c,e) report speedup and panels (b,d,f) report wall-clock time for the steps defined in Algorithm~\ref{algo:Schur} and for the whole run (Total). Each point is the median of five runs; the bars show the interquartile range.}
\label{fig:scalab2}
\end{figure}

% - Geometry-B results (Tests 4-5) -
\begin{figure}[t!]
\centering
\begin{subfigure}{0.48\textwidth}
    \centering
    \includegraphics[width=\linewidth]{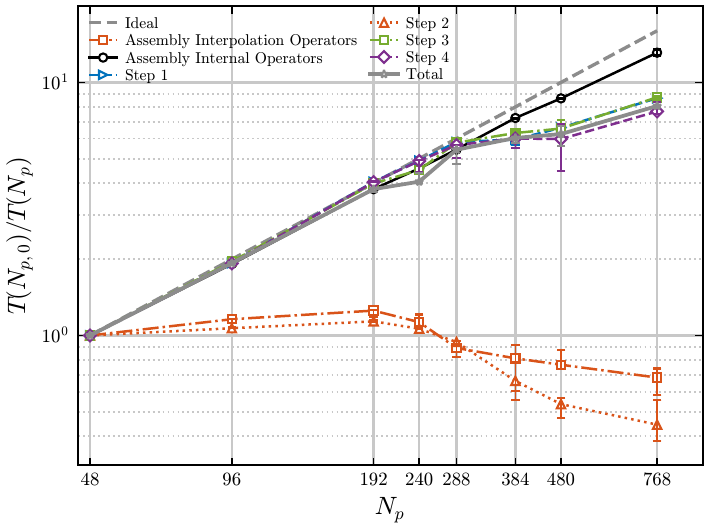}
    \caption{Speedup (Test~4).}
\end{subfigure}\hfill
\begin{subfigure}{0.48\textwidth}
    \centering
    \includegraphics[width=\linewidth]{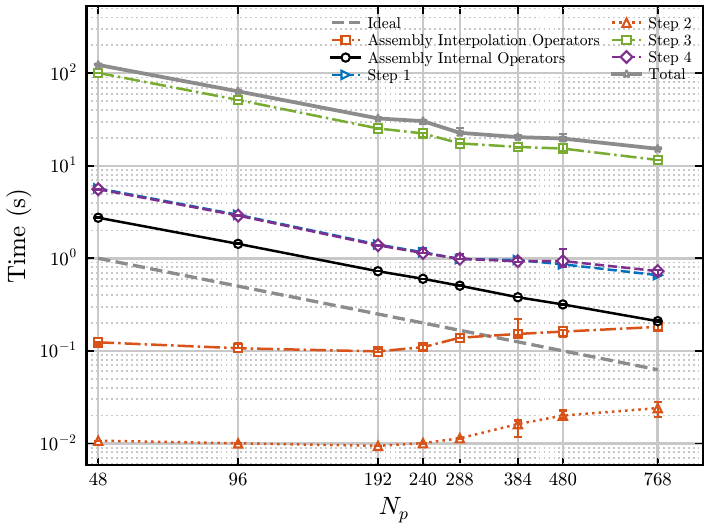}
    \caption{Wall-clock time (Test~4).}
\end{subfigure}

\vspace{0.6em}

\begin{subfigure}{0.48\textwidth}
    \centering
    \includegraphics[width=\linewidth]{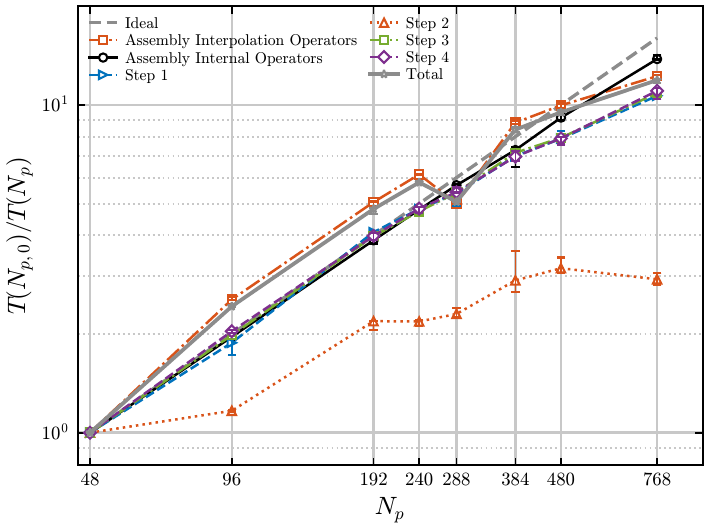}
    \caption{Speedup (Test~5).}
\end{subfigure}\hfill
\begin{subfigure}{0.48\textwidth}
    \centering
    \includegraphics[width=\linewidth]{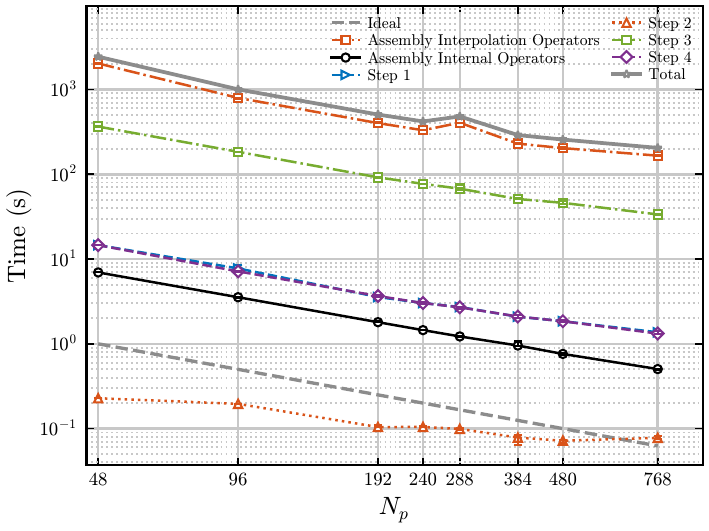}
    \caption{Wall-clock time (Test~5).}
\end{subfigure}
\caption{Strong-scaling results for \textit{Geometry-B}. Panels (a,c) report speedup and panels (b,d) report wall-clock time for the steps defined in Algorithm~\ref{algo:Schur} and for the whole run (Total). Each point is the median of five runs; the bars show the interquartile range.}
\label{fig:scalab3}
\end{figure}

\subsection{Strong scalability}
\label{sec:scalability}

We next assess the strong scalability of \textsc{Internodes} in a distributed-memory setting. 
In all experiments, the problem size is kept fixed while the number of MPI processes \(N_p\) is increased, and we measure the wall-clock time \(T(N_p)\) required to complete the various steps of the algorithm. 
We report the speedup \(S(N_p)=T(N_{p,0})/T(N_p)\), where \(N_{p,0}=48\)
is the smallest process count in the scaling study.

Referring to Algorithm~\ref{algo:Schur}, we assess scalability and runtime by decomposing the overall procedure into the following phases:
\begin{itemize}
    \item \textit{Assembly of the interpolation operators}: construction of the inter-grid interpolation matrices.
    \item \textit{Assembly of the internal operators}: assembly of the local stiffness matrices and right-hand-side vectors.
    \item \textit{Step 1}: solution for the subdomains interior degrees of freedom (Algorithm~\ref{algo:Schur}, lines 3-5).
    \item \textit{Step 2}: evaluation of the interface residual of the two initial subdomain solutions and of the right hand side $\boldsymbol\chi$ of the Schur complement system (\ref{eq:schur}) (Algorithm~\ref{algo:Schur}, lines 6-9).
    \item \textit{Step 3}: solution of the Schur complement system (Algorithm~\ref{algo:Schur}, lines 10-12).
    \item \textit{Step 4}: final subdomain solves with the interface solution imposed as a boundary condition, and update of the global solution (Algorithm~\ref{algo:Schur}, lines 13-16).
    \item \textit{Total}: wall-clock time of the whole run, which also includes the operations not listed above (mesh generation, distribution of the degrees of freedom, setup of the algebraic multigrid preconditioners, error evaluation).
\end{itemize}

All scalability runs were performed on CINECA's Galileo100 (G100) cluster, equipped with dual-socket Intel Xeon Platinum 8276/8276L (2.4\,GHz) nodes (48 cores per node) interconnected via Mellanox InfiniBand (100\,Gb/s).

\subsubsection{Test cases.}
We consider two representative geometries (Fig.~\ref{fig:scalab1}): 
(i) a block-like configuration analogous to the one used in the accuracy tests, i.e.\ \textit{Geometry-A} with hexahedra in both subdomains (see Fig.~\ref{fig:geometryA-hexa}); and 
(ii) a shell-like configuration, denoted as \textit{Geometry-B}, also with hexahedra in both subdomains (see Fig.~\ref{fig:geometryB-tetra}). 
More precisely, \textit{Geometry-B} is the spherical shell centered at the origin with inner radius $0.5$ and outer radius $1$, split by the spherical interface of radius $0.75$: the master subdomain $\Omega_1$ is the inner shell and the slave subdomain $\Omega_2$ is the outer one. The differential problem and the exact solution are the same as in Section~\ref{sec:accuracy}, with Dirichlet boundary conditions imposed on the spheres of radius $0.5$ and $1$. Both setups are partitioned into two subdomains coupled across a non-conforming interface. 
In \textit{Geometry-A}, non-conformity is introduced by prescribing different mesh sizes (and, in Test~3, different polynomial degrees) in the two subdomains (discretization non-conformity), whereas in \textit{Geometry-B} it arises from the mismatch of discretizations across a curved interface (geometric non-conformity). 

The computational domains are partitioned across processors as described in Section~\ref{sec:parallelmethod}. 
Figure~\ref{fig:scalab1} shows the resulting decomposition of the two-subdomain configuration for the representative case \(N_{p,0}=48\) MPI processes, for both geometries; the color of each block encodes the owning MPI process rank, as indicated by the color bar in each panel.

Table~\ref{tab:tests_config} summarizes the configurations adopted in the five numerical tests.
Tests~4 and~5 have the same numbers of degrees of freedom; the larger radius of Test~5 is needed to preserve the optimal convergence order on the curved interface, due to the higher polynomial degree. Indeed, between two successive refinements of \textit{Geometry-B} with $p_1=p_2=2$, the observed order in the broken $H^1$-norm is about $0.5$ for $r_f=10$ and $2.3$ for $r_f=50$.

\begin{table}[t]
    \centering
    \footnotesize
    \begin{tabular}{c c c c c c c c c c}
        \hline
        Test & Geometry & $\Omega_1$ & $\Omega_2$ & $h_1$ & $h_2$ & DoFs (master) & DoFs (slave) & Interpolation & RBF radius $r_f$ \\
        \hline
        1 & A & $\mathbb Q_1$ & $\mathbb Q_1$ & 1.35e-2 & 2.71e-2 & 1.70e7 & 2.15e6 & Lagrange & -  \\
        2 & A & $\mathbb Q_1$ & $\mathbb Q_1$ & 1.35e-2 & 2.71e-2 & 1.70e7 & 2.15e6 & RL-RBF   & 1  \\
        3 & A & $\mathbb Q_2$ & $\mathbb Q_4$ & 2.71e-2 & 1.08e-1 & 1.70e7 & 2.15e6 & RL-RBF   & 1  \\
        4 & B & $\mathbb Q_1$ & $\mathbb Q_1$ & 1.07e-2 & 2.97e-2 & 1.27e7 & 1.60e6 & RL-RBF   & 1  \\
        5 & B & $\mathbb Q_2$ & $\mathbb Q_2$ & 2.14e-2 & 5.93e-2 & 1.27e7 & 1.60e6 & RL-RBF   & 50 \\
        \hline
    \end{tabular}
    \caption{Summary of the configurations used in the five scalability tests.
    Columns \(\Omega_1\) and \(\Omega_2\) report the finite-element spaces on the
    master and slave subdomains, respectively, where \(\mathbb Q_p\) denotes
    elements of degree \(p\) on hexahedra, while \(h_1\) and \(h_2\) are the
    corresponding average mesh diameters; the RL-RBF support radius on subdomain
    \(k\) is \(r=r_f\,h_k\).}
    \label{tab:tests_config}
\end{table}

\subsubsection{Scaling results.}

Figures~\ref{fig:scalab2} and \ref{fig:scalab3} report the speedup (left panels) and wall-clock time (right panels) of the steps introduced above for \textit{Geometry-A} (Tests~1-3) and \textit{Geometry-B} (Tests~4-5), respectively.

Overall, the assembly of the internal operators, as well as Step~1 and Step~4, exhibit good strong scalability up to 768 MPI processes.
The assembly of the interpolation operators displays a suboptimal scaling rate in Tests~1-4, as expected, since it involves operations performed on a subset of the available processes and therefore cannot fully benefit from increased parallelism; in Test~5, where it is dominated by the factorization of $\Phi_{kk}$, which is distributed over all processes, it scales well. In Tests~1-4 this phase takes at most about 2\% of the total time, whereas in Test~5 it accounts for more than 80\% of it. Importantly, this assembly is typically carried out only once and can be amortized in time-dependent or nonlinear settings, where the interpolation operators are reused across multiple solves.

Step~2 (interface residual evaluation) also shows suboptimal scaling. For all tests, however, its cost remains negligible compared with the subdomain solves and thus does not affect the overall scalability, including Test~5, where the larger RL-RBF support radius is handled by the factorization of $\Phi_{kk}$.

Finally, the solution time is dominated by Step~3, which encompasses the repeated subdomain solves and the associated interface interpolation operations required by the Schur-complement procedure. Beyond about 300 processes, the efficiency of Step~3 decreases, since its cost is dominated by solvers preconditioned by algebraic multigrid, whose strong scalability is known to degrade when the number of degrees of freedom per process becomes small~\cite{bangerth2011distributed, Africa2024-lifexcfd} (here about $2\times10^4$ on the master subdomain at 768 processes). Interface residual evaluation remains negligible for both small and large RL-RBF supports (and for Lagrange interpolation), and the overall method retains good scalability in all tests. The interface GMRES problem converges in 6, 6, 8, 7 and 10 iterations for Tests~1-5, respectively, independent of the number of MPI processes.

The speedup of the steps involving linear solves (Steps~1, 3 and~4) also
depends on the polynomial degree. For the same number of degrees of freedom,
high-order discretizations scale better than $p_1=p_2=1$: the difference is
clear for \textit{Geometry-B} from 384 processes on, whereas for
\textit{Geometry-A} it is small and visible only at 768 processes. A plausible
explanation is the larger number of nonzero entries per row, which increases
the computation-to-communication ratio.
%%%%%%%%%%%%%%%%%%%%%%%%%%%%%%%%%%%%%%%%%%%%%%%%%%%%%%%%%%%%%%%%%%%%%%%%%%%%%%%%%

%%%%%%%%%%%%%%%%%%%%%%%%%%%%%%%%%%%%%%%%%%%%%%%%%%%%%%%%%%%%%%%%%%%%%%%%%%%%%%%%%
\section{Conclusion}

This work investigated the performance of \textsc{Internodes}, a non-overlapping domain-coupling strategy for the numerical solution of PDEs on non-conforming discretizations. Using a diffusion--reaction model problem as a benchmark, we carried out a systematic assessment on three-dimensional configurations, including geometrically conforming interfaces, strongly non-conforming mesh pairs, and hybrid tetrahedral--hexahedral discretizations. To the best of our knowledge, this work provides the first detailed scalability analysis of the individual phases of the method, including the effect of the RL-RBF support radius on accuracy and computational cost.

Across all configurations, the method reproduces the optimal algebraic convergence rates dictated by the underlying finite-element discretization. When geometric non-conforming interfaces are present, the use of rescaled localized radial basis functions (RL--RBFs) enables accurate and robust transfer of interface data and preserves the expected convergence, provided that the support radius of RBF is chosen consistently with the discretization order. In particular, our experiments confirm that too small radii may degrade accuracy, whereas sufficiently large supports restore the optimal rates.

We also reported implementation details and parallel experiments demonstrating strong scalability of the overall solver up to 768 MPI processes. The scaling results highlight two main cost drivers: (i) the subdomain solves performed at each iteration on the interface problem, which dominate the solution phase, and (ii) for the large RL-RBF supports required by high-order discretizations on curved interfaces, the factorization of the RBF matrices, which is performed only once and can be amortized in time-dependent settings. For Lagrange interpolation and for RL-RBFs with small support, the assembly of the interpolation operators is inexpensive, and the repeated application of the interpolation is a minor cost in all cases.

Future work will reduce the cost of the assembly of the interpolation operators for large supports and improve the scalability of the subdomain solves, e.g.\ by solving the two subdomain problems concurrently. Further directions include extending the approach to time-dependent, nonlinear, and multiphysics problems, and assessing performance on large-scale application-driven simulations.
%%%%%%%%%%%%%%%%%%%%%%%%%%%%%%%%%%%%%%%%%%%%%%%%%%%%%%%%%%%%%%%%%%%%%%%%%%%%%%%%%

%%%%%%%%%%%%%%%%%%%%%%%%%%%%%%%%%%%%%%%%%%%%%%%%%%%%%%%%%%%%%%%%%%%%%%%%%%%%%%%%%
\section*{Data and Code Availability}
All results of this paper were produced with \texttt{dealii-internodes}, a standalone implementation of the algorithm of Section~\ref{sec:algorithm} that depends only on \dealII{.II} (version 9.8, with Trilinos, p4est and ScaLAPACK) and embeds the necessary \lifex{x} components. The code, the configurations and the results of all the experiments of Section~\ref{sec:accuracy} and Section~\ref{sec:scalability}, are available at \url{https://github.com/filippozacchei/dealii-internodes}; the version used in this paper is archived at \url{https://doi.org/10.5281/zenodo.25633320}.

%%%%%%%%%%%%%%%%%%%%%%%%%%%%%%%%%%%%%%%%%%%%%%%%%%%%%%%%%%%%%%%%%%%%%%%%%%%%%%%%%

%%%%%%%%%%%%%%%%%%%%%%%%%%%%%%%%%%%%%%%%%%%%%%%%%%%%%%%%%%%%%%%%%%%%%%%%%%%%%%%%%
\section*{Declaration of generative AI and AI-assisted technologies in the manuscript preparation process}
During the preparation of this work the authors used Claude (Anthropic) in order to improve the language and readability of the manuscript. After using this tool, the authors reviewed and edited the content as needed and take full responsibility for the content of the published article.

\section*{Acknowledgments}
FZ acknowledges the support of the JRC STEAM STM-Politecnico di Milano agreement.
P.G. has received support from the project PRIN, MUR, Italy, CUP 20227K44ME, and is a member of the Gruppo Nazionale Calcolo Scientifico – Istituto Nazionale di Alta Matematica (GNCS INdAM). 
The authors gratefully acknowledge Universit\`a di Brescia for the HPC resources provided under the agreement with CINECA.
P.C.A. acknowledges support from the European Research Council (ERC) under the European Union's Horizon 2020 Research and Innovation Programme (grant agreement No.~101172493, ``dealII-X'', call HORIZON-EUROHPC-JU-2023-COE-03) and from the INdAM-GNCS 2026 project ``Metodi computazionali avanzati per sistemi complessi: approcci ibridi numerici e machine learning''.
%%%%%%%%%%%%%%%%%%%%%%%%%%%%%%%%%%%%%%%%%%%%%%%%%%%%%%%%%%%%%%%%%%%%%%%%%%%%%%%%%

\small
\bibliography{references.bib}

\end{document}